\documentclass[11pt,a4paper]{article}
\usepackage[T1]{fontenc}
\usepackage{lmodern,amsmath,amssymb,amsthm,mathtools,bm,booktabs,graphicx,microtype}
\usepackage[margin=28mm,top=26mm,bottom=26mm,headheight=15pt]{geometry}
\usepackage{fancyhdr,caption,xcolor}
\usepackage[hidelinks]{hyperref}
\hypersetup{pdftitle={Directed sum-of-squares certificates and Newton comparisons for paired quartic networks},pdfauthor={Kim Phuc Tran}}
\newtheoremstyle{result}{7pt}{7pt}{\itshape}{}{\normalfont\mdseries}{.}{.5em}{}
\theoremstyle{result}
\newtheorem{theorem}{Theorem}
\newtheorem{lemma}[theorem]{Lemma}
\newtheorem{proposition}[theorem]{Proposition}
\newtheorem{corollary}[theorem]{Corollary}
\theoremstyle{definition}
\newcommand{\R}{\mathbb R}
\DeclareMathOperator{\diag}{diag}

\newcommand{\tr}{^{\mathsf T}}

\newcommand{\bdoi}[1]{\url{https://doi.org/#1}}
\makeatletter
\renewcommand\section{\@startsection{section}{1}{\z@}%
  {-3.5ex \@plus -1ex \@minus -.2ex}{2.3ex \@plus .2ex}%
  {\normalfont\Large\mdseries}}
\renewcommand\subsection{\@startsection{subsection}{2}{\z@}%
  {-3.25ex \@plus -1ex \@minus -.2ex}{1.5ex \@plus .2ex}%
  {\normalfont\large\mdseries}}
\makeatother
\begin{document}
\thispagestyle{plain}
\begin{center}
{\LARGE\mdseries Directed sum-of-squares certificates and\\[3pt]
Newton comparisons for paired quartic networks\par}
\vspace{11pt}
{\large Kim Phuc Tran\textsuperscript{1,2}\par}
\vspace{5pt}
{\fontsize{9.5}{12}\selectfont \textsuperscript{1}\,Univ. Lille, ENSAIT, ULR 2461 -- GEMTEX -- Génie et Matériaux Textiles, F-59000 Lille, France\\[2pt]
\textsuperscript{2}\,International Chair in Data Science and Explainable Artificial Intelligence,\\
International Research Institute for Artificial Intelligence and Digital Transformation (IAD),\\
Dong A University, Da Nang, Vietnam\\[4pt]
\href{mailto:kim-phuc.tran@ensait.fr}{kim-phuc.tran@ensait.fr}\quad$\cdot$\quad
\href{https://orcid.org/0000-0002-6005-1497}{ORCID 0000-0002-6005-1497}\par}
\end{center}
\begin{center}\textsc{Abstract}\end{center}\noindent
Which three variables should a sparse sum-of-squares certificate retain on an edge? We answer this question for quartic networks in which opposite forces act on two variables at each vertex and a change of signs makes the interactions attractive. We eliminate the difference within each pair and compute the convex envelope of the site energy as a function of the squared mean. This gives the best diagonal lower bound and a test for global exactness. When a gap remains, adding nonnegative bivariate terms in the means and differences cannot improve the bound. A scalar at each vertex tells us which difference to retain alongside the two means to obtain a strict improvement. In the original coordinates, one triple never suffices, but two complementary triples do. We bound the gain by completing squares along a path. On a family of arbitrarily large networks, the gain scales as the sum of squared mismatches across selected matching edges. On a 50-vertex network, the 13 largest mismatches recovered 87.62\% of the measured gap and the 13 smallest recovered 15.53\%. Under explicit conditions on the coefficients and initialization, paired Newton reduces the objective error to at most 48\% of the error attained by ordinary difference-of-convex iteration at the same update. Of six implementations tested on 100 synthetic paths, block Jacobi Newton reached the prescribed tolerance fastest on every path.



\section{Introduction}

Two prestressed strips mounted in opposition can deform together or move in opposite directions. A common support transmits their average displacement, while a pair of opposed loads acts on their difference. Experiments on prestressed composite strips \cite{Wang} motivate a reduced model in which these two modes enter the energy differently. A positive quartic term limits the displacement. A sufficiently large negative quadratic contribution in the common mode permits two stable configurations.

In a network of such pairs, the interaction between neighboring sites involves only their means. Yet a polynomial certificate for an edge can depend on which site's difference it retains. We determine this choice from a convex relaxation and estimate how much it improves the bound at a fixed polynomial degree.

Let \(J=J^\top\succeq0\) be an \(m\)-by-\(m\) matrix and take \(a_i,d_i,b_i>0\). At vertex \(i\) introduce \(x_i^\pm=h_i\pm t_i\), with mean \(h_i\) and contrast \(t_i\). We study
\begin{align}
 E_*&=\min_{h,t\in\R^m} E(h,t),\qquad
 E(h,t)=\sum_{i=1}^m P_i(h_i,t_i)-h^\top Jh,\label{eq:model}\\
 P_i(y,z)&=\tfrac{a_i}{2}(y^4+6y^2z^2+z^4)+d_i(y^2+z^2)-2b_i z .\nonumber
\end{align}
The quartics make the minimum attainable. In the \(x\) coordinates the convex component is the sum of \(a_i(x_i^\pm)^4/4+d_i(x_i^\pm)^2/2\) over both signs, with the linear field \(-b_i(x_i^+-x_i^-)\). Thus \eqref{eq:model} specifies both the objective and a particular difference-of-convex (DC) decomposition. The quadratic couples the means, while the field acts only on the contrasts.

Unless explicitly stated otherwise, the undirected graph of nonzero off-diagonal entries is connected. We assume that signs \(\sigma_i\in\{-1,1\}\) exist with \(\sigma_i J_{ij}\sigma_j\ge0\). One graph traversal assigns the signs and detects an inconsistent cycle. Replacing \(h_i\) by \(\sigma_i h_i\) and conjugating \(J\) by the sign matrix preserves all values. Henceforth \(J\) denotes the switched nonnegative matrix. Taking absolute means cannot increase the objective.

Le Thi and Pham Dinh \cite{DC05,DC} show how the choice of a DC decomposition affects the iterates of the DC algorithm (DCA). For \eqref{eq:model}, ordinary DCA replaces the negative quadratic by its tangent and minimizes the resulting convex function. Boosted DCA \cite{BDCA} takes a further step along the same direction. For a polynomial objective, one can minimize exactly along the ray \cite{ray}. We give a two-vertex example in which this extra step reverses the order of the objective values attained by ordinary DCA and paired Newton. Related work studies bundle models for nonsmooth DC programs \cite{bundle} and worst-case bounds for boosted DCA \cite{performance}.

After we switch signs, all off-diagonal mixed partials in the \(x\) coordinates are nonpositive. The objective is therefore continuously submodular on every compact box. Coercivity allows us to restrict the search to a sufficiently large box and apply the convex extensions of Bach \cite{Bach}. For the present network, we derive a finite-dimensional relaxation that assigns a price to each vertex and identifies exactly when the bound falls short of the global minimum. Squared amplitudes also occur in discrete ground-state calculations \cite{Hauck}. Here the opposing fields can destroy convexity in the squared amplitudes near zero.

Ahmadi, Dibek and Hall \cite{SPQ} ask when a nonnegative sum of a separable polynomial and a quadratic can be decomposed into individually nonnegative terms of these two types. Their Lemma 2.6 gives an example with opposing fields at the boundary \(d=0\) of our model. Polynomial moment relaxations \cite{Lasserre2001} and their sparse variants \cite{Waki2006} use positive semidefinite moment matrices and dual sums of squares (SOS). Chen et al.~\cite{Chen} vary the size and number of selected subsets. Korda et al.~\cite{Korda} bound the convergence rate as the relaxation order increases on compact semialgebraic sets with correlative sparsity. We keep the degree at four and ask which subsets improve the bound on an unconstrained network.

The choice of coordinates matters even on one edge. Three linear forms in the means and contrasts can involve all four physical variables. Proposition~\ref{prop:physical} gives the minimum number of triples needed when each block must use a subset of those physical variables.

Monotone Newton iterations for nonlinear eigenproblems \cite{Choi} and Jacobi-based nonlinear preconditioning \cite{Brenner} exploit inverse-positive matrices. We use this property to solve the envelope equations in Section~\ref{sec:computation} and to compare four trajectories in Section~\ref{sec:comparison}. The experiments then ask how much of the gap a fixed number of blocks can recover and how long each method takes to reach the same accuracy. We interpret vector inequalities componentwise.

\section{The best price bound and its exactness}\label{sec:price}

For \(p\ge0\) eliminate the contrast by writing \(g_i(p)=P_i(\sqrt p,\tau_i(p))\), where
\begin{equation}\label{eq:cubic}
 a_i\tau_i^3+(d_i+3a_i p)\tau_i=b_i .
\end{equation}
The left side is strictly increasing in \(\tau_i\), so the unique solution is positive. Implicit differentiation gives
\begin{align}
 \tau_i'&=-3a_i\tau_i/[d_i+3a_i(p+\tau_i^2)],\nonumber\\
 g_i'&=d_i+a_i p+3a_i\tau_i^2,\qquad
 g_i''=a_i-\frac{18a_i^2\tau_i^2}{d_i+3a_i(p+\tau_i^2)}.\label{eq:curv}
\end{align}
In particular \(g_i''\) is strictly increasing to \(a_i\), since \((d_i+3a_i p)/\tau_i^2\) increases strictly.

\begin{lemma}\label{lem:contact}
If \(g_i''(0)\ge0\), set \(q_i=0\). Otherwise there is a unique \(q_i>0\) such that
\[
 q_i g_i'(q_i)=g_i(q_i)-g_i(0).
\]
With \(\theta_i=g_i'(q_i)\), the closed convex envelope on the nonnegative axis is
\begin{equation}\label{eq:env}
 G_i(p)=
 \begin{cases}
  g_i(0)+\theta_i p,&0\le p\le q_i,\\
  g_i(p),&p\ge q_i .
 \end{cases}
\end{equation}
The functions agree exactly at zero and on \([q_i,\infty)\).
\end{lemma}
\begin{proof}
Drop the subscript. The derivative of \(p g'(p)-g(p)+g(0)\) is \(p g''(p)\). When \(g''(0)<0\) this expression first decreases from zero and then increases to infinity. Its positive zero minimizes the secant slope \((g(p)-g(0))/p\). The chord is below the function, strictly so in its interior, and joins the convex branch tangentially. Every convex minorant is below that chord between its endpoints. The other case follows directly from convexity.
\end{proof}

Define the price bound and the convex objective by
\begin{align}
 L(w)&=\sum_i\min_{y,z}\{P_i(y,z)-w_i y^2\},\qquad
 L_2=\sup_{\diag(w)-J\succeq0} L(w),\label{eq:price}\\
 \Phi(p)&=\sum_i G_i(p_i)-\sqrt p^\top J\sqrt p,\qquad p\ge0 .\label{eq:Phi}
\end{align}
The square root is componentwise. The geometric mean is concave, so each off-diagonal contribution to \(\Phi\) is convex. This objective is coercive. Replacing \(g_i\) by \(G_i\) leaves its minimum after any linear tilt unchanged. Thus every feasible price gives \(L(w)\le\min\Phi\le E_*\). For any positive vector \(u\), the choice \(w_i=(Ju)_i/u_i\) is feasible because
\begin{equation}\label{eq:laplace}
 y^\top(\diag(w)-J)y
 =\sum_{i<j}J_{ij}u_i u_j(y_i/u_i-y_j/u_j)^2 .
\end{equation}
The right side vanishes at \(u\).

\begin{theorem}\label{thm:contact}
The price maximum is attained and equals \(\min_{p\ge0}\Phi(p)\). Put \(M_{\theta}=\diag(\theta)-J\).
\begin{enumerate}
\item If \(M_{\theta}\succeq0\), zero means with \(t_i=\tau_i(0)\) are globally optimal. The nonnegative relaxed means are precisely \(u\in\ker M_{\theta}\) with \(0\le u_i\le\sqrt{q_i}\). A nonzero such vector solves the original problem exactly when \(u_i^2=q_i\) for every \(i\).
\item If \(M_{\theta}\not\succeq0\), the relaxed optimizer \(\hat p\) is unique and strictly positive. In that case
\[
 L_2=E_*\quad\Longleftrightarrow\quad
 \hat p_i\ge q_i\quad\text{for all }i.
\]
At contact the only global means are \(\pm\sqrt{\hat p}\) and the optimal contrasts are \(\tau_i(\hat p_i)\).
\end{enumerate}
\end{theorem}
\begin{proof}
The difference between \(\Phi(p)\) and \(\Phi(0)\) is the sum of \(\sqrt p^\top M_{\theta}\sqrt p\) and the nonnegative excesses over the supporting lines in \eqref{eq:env}. If \(M_{\theta}\succeq0\), the price \(\theta\) proves equality and the vanishing conditions give the relaxed minimizers. A nonzero nonnegative vector in the kernel is positive by connectivity. Lemma~\ref{lem:contact} gives the original contact condition.

Otherwise a negative direction of \(M_{\theta}\) may be taken nonnegative by absolute values. Scaling that direction by a small positive scalar reduces \(\Phi\), since the excesses are of smaller order than the squared scale. A nonzero minimizer must have all means positive. Adding a small mean at a zero vertex next to a positive one gives a strictly negative linear term and only quadratic local changes. At a minimizer put \(\bar h=\sqrt{\hat p}\). Differentiation gives
\[
 w_i=G_i'(\hat p_i)=(J\bar h)_i/\bar h_i .
\]
Each component minimizes its linearly tilted envelope and \eqref{eq:laplace} gives equality in the price bound. At least one coordinate lies strictly above \(q_i\), since otherwise \(w=\theta\) would make \(M_{\theta}\) positive semidefinite.

If two positive minimizers existed, equality of the convexity inequalities along their segment would hold on every edge. Equality for each geometric mean forces proportional endpoint vectors on that edge. Connectivity makes the proportionality global. The strictly convex portion at a vertex above contact excludes distinct proportional minimizers. Equality with the original minimum now requires and suffices for contact at each vertex. The positive edges enforce a common sign at any nonzero optimum attaining this bound.
\end{proof}

\begin{corollary}\label{cor:test}
Let \(r_i=\sqrt{q_i}\). If \(Jr\ge\diag(\theta)r\), then \(L_2=E_*\).
\end{corollary}
\begin{proof}
Only the second case of Theorem~\ref{thm:contact} with some \(r_i>0\) needs proof. If \(\alpha=\min_{r_i>0}\bar h_i/r_i<1\), an attaining site satisfies
\((J\bar h)_i=\theta_i\bar h_i=\alpha\theta_i r_i\le\alpha(Jr)_i\le(J\bar h)_i\).
Equality forces the same ratio at every neighbor. Propagation gives \(\bar h=\alpha r\), contradicting the existence of a coordinate strictly above contact.
\end{proof}
\section{Selecting three variables at fixed degree}\label{sec:edgesos}

In this section the graph is connected, \(m\ge2\), and signs have been chosen so that the edge weights are positive. Denote the undirected edges by \(\mathcal E\) and their two orientations by \(\overrightarrow{\mathcal E}\). Write \(\Sigma_4(z)\) for sums of squares of polynomials of degree at most two in the listed coordinates and \(\mathcal Q_+\) for nonnegative homogeneous quadratic forms. The base cone and its directed enlargements are
\begin{align}
 \mathcal C_0&=\sum_i\Sigma_4(h_i,t_i)+
 \sum_{\{i,j\}\in\mathcal E}\mathcal Q_+(h_i,h_j),\nonumber\\
 \mathcal C(\mathcal A)&=\mathcal C_0+
 \sum_{i\to j\in\mathcal A}\Sigma_4(h_i,h_j,t_j),\qquad
 B(\mathcal A)=\sup\{b:E-b\in\mathcal C(\mathcal A)\}.\label{eq:cone}
\end{align}
In particular \(B_{i\to j}=B(\{i\to j\})\). The Gram matrices have orders \(6,2,10\), respectively. A block using both contrasts on an edge would have order 15. The direction specifies which contrast enters the smaller block.

\subsection{An exact test for a collection of directed blocks}

When \(M_{\theta}\not\succeq0\), use the solution of Theorem~\ref{thm:contact} to define
\begin{equation}\label{eq:rho}
 \bar h_i=\sqrt{\hat p_i},\quad z_i=h_i/\bar h_i,\quad s_i=z_i^2,\quad
 \rho_i=\max\{1,q_i/\hat p_i\},\quad v_i=\rho_i-1 .
\end{equation}
Call a vertex \(k\) with \(\hat p_k>q_k\) an \emph{anchor}. At least one exists by the proof of Theorem~\ref{thm:contact}. An anchor has \(v_k=0\). The converse can fail at equality.

\begin{theorem}\label{thm:edgesos}
One has \(B(\varnothing)=L_2\). If \(M_{\theta}\succeq0\), all the bounds equal \(E_*\). Otherwise, for any \(\mathcal A\subseteq\overrightarrow{\mathcal E}\),
\begin{equation}\label{eq:directedtest}
 B(\mathcal A)>L_2\quad\Longleftrightarrow\quad
 \text{some }i\to j\in\mathcal A\text{ has }v_i<v_j .
\end{equation}
For a collection of four-variable edge blocks the test is \(v_i\ne v_j\) on at least one selected edge. Whenever \(L_2<E_*\), one directed block suffices for strict improvement.
\end{theorem}

\begin{proof}
A nonnegative bivariate quartic is in \(\Sigma_4\), by homogenization and Hilbert's theorem on ternary quartics \cite{PfisterScheiderer2012}. When \(M_{\theta}\succeq0\), take a positive eigenvector \(u\) for its least eigenvalue by applying Perron--Frobenius to \(cI-M_{\theta}\) for large \(c\). Split \(h^\top M_{\theta} h\) into the diagonal with entries \((M_{\theta}u)_i/u_i\) and the edge squares from \eqref{eq:laplace}. The remaining site terms \(P_i-\theta_i h_i^2-g_i(0)\) are nonnegative. This proves the first case.

Now suppose \(M_{\theta}\not\succeq0\). Set \(w_i=(J\bar h)_i/\bar h_i\), \(c_i=\min(P_i-w_i h_i^2)\), \(R_i=P_i-w_i h_i^2-c_i\), and \(\omega_{ij}=J_{ij}\bar h_i\bar h_j\). Then
\begin{equation}\label{eq:sparse-price}
 E-L_2=\sum_i R_i+\sum_{\{i,j\}\in\mathcal E}\omega_{ij}(z_i-z_j)^2\in\mathcal C_0.
\end{equation}
We first prove that a collection of unsuccessful choices cannot improve the bound jointly. At site \(i\) use the probability law
\begin{equation}\label{eq:sos-law}
 \Pr(s_i=\rho_i)=1/\rho_i,\quad
 \Pr(s_i=0)=1-1/\rho_i,\qquad t_i=\tau_i(\hat p_i s_i)
\end{equation}
with equiprobable signs for a nonzero \(z_i\). It is supported on the zeros of \(R_i\) by the contact description. Here \(\mathbb E s_i=1\) and \(\operatorname{Var}(s_i)=v_i\). On each quadratic edge block prescribe \(\Lambda(z_i z_j)=1\) with unit diagonal moments. Thus the corresponding edge square has value zero.

On any chosen arc with \(\rho_i\ge\rho_j\), set \(z_i=z_j\) using site \(j\)'s law. To match site \(i\)'s fourth moment, add to this expectation the linear functional
\[
 f\longmapsto(\rho_i-\rho_j)[z_i^4]f
\]
in normalized coordinates. It is nonnegative on squares of quadratics since \([z_i^4]f^2=([z_i^2]f)^2\) for \(\deg f\le2\). Distinct underlying edges share at most one vertex. Their functionals agree on the shared site variables or the shared mean. If both orientations of one edge are selected, the two ratios agree and the same signed law works for both. The prescriptions therefore define one linear functional on the span of the block monomials. It is nonnegative on the cone, satisfies \(\Lambda(1)=1\) and annihilates \eqref{eq:sparse-price}. This gives \(B(\mathcal A)\le L_2\). When the ratios agree, the common law also gives both contrasts and handles a full edge block.

For the other direction, the construction in Theorem~\ref{thm:gain} below uses only \eqref{eq:sparse-price} and the contact description. It gives a positive improvement on every arc with \(\rho_i<\rho_j\). A full edge block contains either orientation. Finally, if \(L_2<E_*\), some \(v_j>0\). A path to that vertex from an anchor contains an increasing arc.
\end{proof}

\begin{corollary}\label{cor:sosnegative}
The best bound remains \(L_2\) if one permits every decomposition
\[
 E-\lambda=Q(h,t)+U(h)+V(t)+\sum_{i,j} W_{ij}(h_i,t_j)
\]
into globally nonnegative polynomials with \(\deg Q\le2\). Even with separate dense blocks in the means and in the contrasts, no collection of bivariate blocks in these coordinates improves \(L_2\). Three variables suffice for strict improvement whenever there is a gap.
\end{corollary}
\begin{proof}
All summands have degree at most four since nonnegative leading forms of higher degree cannot cancel. The base certificate is allowed. In the nonzero case use \eqref{eq:sos-law} on each site. For the means put
\[
 \Lambda(f)=\tfrac12\big(f(\bar h)+f(-\bar h)\big)
      +\sum_i \hat p_i^2 v_i [h_i^4]f .
\]
This is nonnegative on nonnegative quartics by restriction to the coordinate axes and matches each univariate mean law through degree four. For the contrasts take the product of their marginal laws. For each \(W_{ij}\) with \(i\ne j\) use independent marginals. For \(Q\) take the independent contrasts and an independent fair choice of \(h=\pm\bar h\). These choices agree on shared monomials, including \(h_i t_j\) by sign symmetry. Hence \(\lambda\le\Lambda(E)=L_2\). The last assertion follows from Theorem~\ref{thm:edgesos}.
\end{proof}

\subsection{A constructive lower bound on the improvement}\label{sec:gain}

Fix \(i\to j\) with \(\Delta=\rho_j-\rho_i>0\). We construct a certificate with a scalar step \(\lambda\). Its cost depends only on the edge and a path to an anchor. The key is to interpolate \(s_j\) by an affine function of \(t_j\) at the zeros of \(R_j\). Since \(\hat p_j<q_j\), put
\[
 \ell=\rho_j\,\frac{\tau_j(0)-t_j}{\tau_j(0)-\tau_j(q_j)} .
\]
Choose a shortest path from an anchor \(k\) to the set \(\{i,j\}\). Denote its endpoint by \(r\) and the other endpoint of the selected edge by \(o\). The path can be empty, with \(k=r=i\). Write \(V_P\) for its vertices together with \(i,j\). Orient the path from \(k\) to \(r\) and the selected edge from \(j\) to \(i\) for the next identity only.

Initialize \(F_l=G_l=0\) on \(V_P\). Add the following terms to the indicated \(F_l\), summing contributions if the indices coincide.
\[
  F_i\gets s_i^2-\rho_i s_i,\qquad
  F_j\gets(\rho_j-2\ell)s_j+\ell^2,\qquad
  F_k\gets F_k+\Delta(1-s_k).
\]
For \(e=(a,b)\) write \(d_e=z_a-z_b\). On path edges set \(Y_e=\Delta(z_a+z_b)\) and on the selected edge set \(Y_e=(z_j+z_i)L\) with \(L=2\ell-\rho_o\). Expansion gives
\begin{equation}\label{eq:transfer}
 \Delta=\sum_{l\in V_P}F_l-(s_i-\ell)^2+\sum_e d_eY_e .
\end{equation}
Indeed, the two endpoint terms, the negative square and the selected edge give \(\Delta s_r\). The path telescopes to \(\Delta(s_k-s_r)\).

Fix \(\xi>0\). Use the separable majorants
\[
 M_e=\begin{cases}
  2\Delta^2(s_a+s_b),&e\text{ on the path},\\
  \xi(s_i^2+s_j^2)+2L^4/\xi,&e\text{ the selected edge}.
 \end{cases}
 \qquad
 \sum_{l\in V_P}G_l=\sum_e\frac{M_e}{4\omega_e},
\]
assigning each term to its own vertex, including \(L^4\) to \(j\). On a path edge \(M_e-Y_e^2=\Delta^2 d_e^2\). On the selected edge the difference equals
\[
 \sum_{a\in\{i,j\}}\left(\sqrt\xi\,s_a-L^2/\sqrt\xi\right)^2+(z_i-z_j)^2 L^2.
\]

\begin{theorem}\label{thm:gain}
For every \(\lambda\ge0\) for which the infima are finite, define
\begin{equation}\label{eq:profile}
 D_P(\lambda)=\lambda\Delta+\sum_{l\in V_P}
 \inf_{h_l,t_l}\{R_l-\lambda F_l-\lambda^2G_l\}.
\end{equation}
Then \(B_{i\to j}-L_2\ge D_P(\lambda)\). This concave function satisfies
\(D_P(\lambda)=\lambda\Delta+O(\lambda^2)\) as \(\lambda\downarrow0\).
More explicitly, let
\[
 a'_l=\sup_{R_l>0}\frac{F_l^2}{R_l(1+R_l)},\qquad
 b'_l=\sup\frac{G_l}{1+R_l},\qquad
 M=\Delta^2/2+\sum_{l\in V_P}(a'_l/2+b'_l).
\]
These constants are finite and
\begin{equation}\label{eq:delta}
 B_{i\to j}-L_2\ge D_P\big(\Delta/(2M)\big)\ge\Delta^2/(4M).
\end{equation}
\end{theorem}
\begin{proof}
Subtract \(\lambda\) times \eqref{eq:transfer} from \eqref{eq:sparse-price}. For every touched edge complete the square using
\[
 \omega_e d_e^2-\lambda d_eY_e+\lambda^2 M_e/(4\omega_e)
 =\left(\sqrt{\omega_e}d_e-\lambda Y_e/(2\sqrt{\omega_e})\right)^2
    +\lambda^2(M_e-Y_e^2)/(4\omega_e).
\]
These terms lie in the allowed blocks, as does \(\lambda(s_i-\ell)^2\). After subtracting its infimum each remaining site polynomial is a nonnegative bivariate quartic, hence a sum of squares. Untouched summands remain available. This proves the bound. The infimum of the indicated concave quadratics in \(\lambda\) is concave since \(G_l\ge0\).

Each \(F_l\) vanishes at every zero of \(R_l\). At \(i\) the possible values of \(s_i\) are \(0,\rho_i\) or only \(1=\rho_i\). At \(j\), \(\ell=s_j\) on the two contact squares. At \(k\), \(s_k=1\). These zeros are isolated with positive definite Hessian. Indeed the contrast has positive curvature, and the reduced curvature at a nonzero minimizing mean with square \(p\) equals \(4p g_l''(p)>0\). A zero mean occurs only at positive contact threshold and price \(\theta_l\), where \(g_l'(0)>\theta_l\). Its reduced curvature is \(2(g_l'(0)-\theta_l)>0\). The Schur complement now gives the claim. Consequently \(F_l^2=O(R_l)\) near the zeros. Positive definite quartic leading forms of \(R_l\) give finiteness at infinity.

Young's inequality yields
\[
 R_l-\lambda F_l-\lambda^2 G_l
 \ge \big[\tfrac12-\lambda^2(a'_l/2+b'_l)\big]R_l
      -\lambda^2(a'_l/2+b'_l).
\]
For \(\lambda^2 M\le1/2\), summation proves \(D_P(\lambda)\ge\lambda\Delta-\lambda^2 M\). Evaluation at the site zeros gives \(D_P(\lambda)\le\lambda\Delta\). The stated step satisfies the restriction because \(M\ge\Delta^2/2\).
\end{proof}

The constants in \eqref{eq:delta} depend on the data. In computation one can bypass them by testing \eqref{eq:profile} directly. Each infimum has the form
\(A p^2+B(t)p+C(t)\), \(p=h_l^2\ge0\), with \(B,C\) of degrees at most two and four. For small steps \(A>0\), so the remaining function is
\[
 C(t)-\frac{\min\{B(t),0\}^2}{4A}.
\]
It suffices to check stationary points of two quartics and the real zeros of \(B\), with constant branches handled by evaluation. Thus one can halve a positive trial step until \(D_P(\lambda)\ge\lambda\Delta/2\), using only scalar polynomial calculations after the envelope solve. A finite-precision implementation must enclose the contact and price data or verify the final polynomial identity independently.

\begin{corollary}\label{cor:packing}
Index a finite list of constructions by \(P\), each using a selected arc in \(\mathcal A\). For any \(\alpha_P\ge0\) with \(\sum_{P:l\in V_P}\alpha_P\le1\) at every vertex,
\[
 B(\mathcal A)-L_2\ge\sum_P\alpha_P D_P(\lambda_P).
\]
\end{corollary}
\begin{proof}
Each proof consumes only its site residuals and touched edge squares. A vertex budget of one also bounds the total weight charged to every incident edge. Sum the weighted certificates and retain the unused nonnegative multiples in \eqref{eq:sparse-price}.
\end{proof}

\subsection{A sharp quadratic order on graphs of arbitrary size}\label{sec:sharp}

Partition the vertices into anchors and a nonempty set \(W\) of other vertices. Assign distinct anchors to the vertices \(j\in W\) along a matching. Put \(q=75/49\), take \(0\le x_j\le1/4\) independently, and set
\[
\begin{array}{c|ccccc}
 &a&d&b&\hat p&w\\ \hline
 \text{anchor}&1&1&641/512&3&259/64\\
 j\in W&1&23/49&72/49&q/(1+x_j)&110/49
\end{array}
\]
Choose a connected graph with positive weights \(\omega_e\), equal to \(1/4\) on the matching. For its weighted Laplacian \(L_\omega\) put \(U=\diag(\sqrt{\hat p})\) and
\[
 J=\diag(w)-U^{-1}L_\omega U^{-1}.
\]
Require \(2\sum_{e\ni l}\omega_e<w_l\hat p_l\) at each vertex. This allows arbitrary additional edges of sufficiently small weight and implies \(J\succ0\) by row dominance of \(UJU\).

\begin{theorem}\label{thm:sharp}
Let \(\mathcal A\) consist of the arcs from the assigned anchors to their partners. Then \(v_j=x_j\) on \(W\) and
\begin{equation}\label{eq:uniform}
 \frac1{64}\sum_{j\in W} x_j^2
 \le B(\mathcal A)-L_2\le E_*-L_2
 \le\frac{q^2}{2}\sum_{j\in W}\frac{x_j^2}{(1+x_j)^2}.
\end{equation}
In particular, when the gap is positive, these blocks recover at least \(1/(32q^2)=2401/180000\) of it. The exponent two is sharp as the mismatches tend to zero.
\end{theorem}
\begin{proof}
On \(W\), \(\tau(0)=1,\ \tau(q)=2/7\) and the slope of the chord to \(q\) equals \(g'(q)=110/49\). At an anchor \(\tau(3)=1/8\), \(g'(3)=259/64\) and \(g(3)-3g'(3)=-39299/8192< -b^2\le g(0)\). Hence 3 lies strictly above its contact threshold. The given prices certify the relaxed solution by \eqref{eq:laplace}, since \(J\bar h=\diag(w)\bar h\). For the upper bound evaluate the original energy at the relaxed means with minimizing contrasts. Taylor's inequality \(g''\le1\) bounds the loss below contact by \((q-\hat p_j)^2/2\).

For one matched arc \(i\to j\) take \(x=x_j\), \(\rho=1+x\), \(\lambda=x/32\) and \(\xi=\rho\). The path is empty. The two polynomials
\begin{equation}\label{eq:localtest}
 R_l-\lambda F_l-\lambda^2G_l+\lambda x/4,\qquad l=i,j,
\end{equation}
are nonnegative throughout \(0\le x\le1/4\). Appendix~\ref{app:uniform} gives the rational coefficient check, including the endpoint where strictness disappears. The profile therefore gives at least \(\lambda x/2=x^2/64\). Corollary~\ref{cor:packing} adds these contributions without overlap. Taking one pair with \(x\downarrow0\) proves sharpness.
\end{proof}

The transfer can also start away from the selected edge. Consider the path \(k,i,j\), with both weights \(1/8\). Use the anchor row at \(k\) and the second row at \(i,j\) with \(\hat p_i=q(7/8)^2,\ \hat p_j=q(3/4)^2\). Define \(J\) as above. These parameters lie outside the matching theorem. The same contact calculation gives \(\Delta=16/9-64/49=208/441\). For the single arc \(i\to j\) take \(\lambda=\Delta/256\) and \(\xi=16/9\). The three site infima in \eqref{eq:profile} are each at least \(-\lambda\Delta/6\), as verified by rational Bernstein subdivision in Online Resource~1. Thus
\[
 B_{i\to j}-L_2\ge\Delta^2/512=169/388962,\qquad B_{j\to i}=L_2 .
\]
Here the extra edge \(k,i\) enters only through its original quadratic square.

\subsection{Blocks in the original coordinates}\label{sec:physical}

The variables on the arc \(i\to j\) span the same space of linear forms as
\[
 x_i^++x_i^-,\quad x_j^+,\quad x_j^- .
\]
Thus a single directed block uses all four physical coordinates. The distinction matters when a sparse relaxation accepts only subsets of the original coordinates.

\begin{proposition}\label{prop:physical}
Adding a single degree-four SOS block in any three distinct physical coordinates to \(\mathcal C_0\) leaves the bound at \(L_2\). If \(L_2<E_*\), two such blocks suffice for a strict improvement. In particular, on any edge with \(v_i=0<v_j\) one may use
\[
 \Sigma_4(x_i^+,x_j^+,x_j^-)
 \quad\text{and}\quad
 \Sigma_4(x_i^-,x_j^+,x_j^-).
\]
\end{proposition}

\begin{proof}
For one triple it suffices to treat the case \(L_2<E_*\). Extend the functional in Theorem~\ref{thm:edgesos} by using independent site laws \eqref{eq:sos-law} across the sites represented in the triple. To check consistency, the span of the base blocks consists of site polynomials and the cross terms \(h_a h_b\) on edges. Each pair of represented sites has at least one site with only one physical variable in the triple. In the expansion of \(h_a h_b\) at least one cross monomial therefore uses an absent coordinate. That monomial cannot cancel against any other edge or site term. The intersection with the triple's polynomial space consequently contains only sums of site polynomials. Their prescribed moments agree.

For two triples suppose the bound still equals \(L_2\). There is a supporting functional \(\Lambda\) on the span of the enlarged cone with \(\Lambda(1)=1\), nonnegative on the cone and zero on \(E-L_2\). To see this, \(E+C\) is in the relative interior for sufficiently large \(C\). In each triple with coordinates \(u_1,u_2,u_3\) allocate a small positive multiple of \(1+\sum_a u_a^4\). This polynomial has a positive definite Gram representation. Indeed, with \(v=(1,u_1,u_2,u_3)\), the sum of \((v_a^2-v_b^2)^2\) over \(a<b\), twice the sum of \((v_av_b)^2\) over \(a<b\), and \(\sum_a v_a^4\) equals \(4\sum_a v_a^4\). The polynomials inside these squares span the space of polynomials of degree at most two. Allocate positive definite forms on each edge by increasing its diagonal terms. The remaining site quartics have positive leading forms. Adding large constants makes them interior points of the bivariate nonnegative cone, which equals the SOS cone. The addition map is open onto its range. A supporting hyperplane at \(E-L_2\) therefore has strictly positive value on \(1\), giving the normalization.

By \eqref{eq:sparse-price}, \(\Lambda(R_l)=0\) and \(\Lambda((z_a-z_b)^2)=0\) on every edge. Cauchy--Schwarz on the edge forms makes all \(\Lambda(s_l)\) equal. For any site polynomial \(A\) of degree at most four vanishing at every zero of \(R_l\), we have \(\Lambda(A)=0\). In fact the estimate in Theorem~\ref{thm:gain} gives \(R_l\pm\epsilon A+C_A\epsilon^2\ge0\) for small \(\epsilon>0\). Apply \(\Lambda\) and let \(\epsilon\) decrease to zero. At an anchor use \(A=s_l-1\). Hence \(\Lambda(s_l)=1\) throughout the graph.

Put \(t_i^*=\tau_i(\hat p_i)\) and
\(X_\pm=(x_i^\pm\mp t_i^*)/\bar h_i\).
At the nonzero contacts of \(i\), \(X_\pm^2=1\). If a zero contact also occurs, then \(s_i=0\) there. For each of \(X_\pm^2-1\) and \(X_\pm^4-1\), subtracting a suitable multiple of \(1-s_i\) gives a polynomial vanishing at all contacts. Thus
\(\Lambda(X_\pm^2)=\Lambda(X_\pm^4)=1\).
Since \(X_++X_-=2z_i\) and \(\Lambda(z_i z_j)=1\), the two nonnegative numbers \(\Lambda((X_\pm-z_j)^2)\) sum to zero. Also \(\Lambda((X_\pm^2-1)^2)=0\).

At site \(j\), the affine function \(\ell\) in Section~\ref{sec:gain} agrees with \(s_j\) at both contact squares. This gives
\(\Lambda(\ell)=1\) and \(\Lambda(s_j\ell)=\rho_j\).
Cauchy--Schwarz in either triple, first with \(X_\pm-z_j\) and \((X_\pm+z_j)\ell\), then with \(X_\pm^2-1\) and \(\ell\), yields
\[
 \rho_j=\Lambda(s_j\ell)=\Lambda(X_\pm^2\ell)=\Lambda(\ell)=1,
\]
contradicting \(v_j>0\). A path from an anchor to a vertex with positive \(v\) has an edge of the required type at its first positive value.
\end{proof}

\section{Computing and strengthening the bound}\label{sec:computation}

\subsection{Monotone solution of the envelope equations}

A scalar quartic equation determines each positive threshold. At a single site write \(T=\tau(0)\), \(c=d/a\). By \eqref{eq:curv}, \(q>0\) exactly when \(15T^2>c\). In this case set \(z=\tau(q)\). Subtracting the two cubic equations gives
\[
 q=\frac{(T-z)(c+T^2+Tz+z^2)}{3z}.
\]
The tangent condition of Lemma~\ref{lem:contact} reads
\(a q^2/2=V(z)-V(T)\) for \(V(z)=az^4/2+dz^2-2bz\).
Factoring the right side as \(a(z-T)^2(2c+z^2+2Tz+3T^2)/2\) gives
\[
 (c+T^2)^2+2(c+T^2)Tz-(16c+24T^2)z^2-16Tz^3-8z^4=0 .
\]
There is one sign change. The polynomial is positive at zero and takes value
\((c+3T^2)(c-15T^2)<0\) at \(T\). Bisection therefore suffices.

Let \(A_i=\sqrt{d_i/a_i}\), \(r_i=\sqrt{q_i}\) and
\[
 K_i(s)=s G_i'(s^2)=
 \begin{cases}
  \theta_i s,&0\le s<r_i,\\
  s g_i'(s^2),&s\ge r_i .
 \end{cases}
\]
The right derivative \(K'_{i,+}\) uses the second formula at \(r_i\).
Each \(K_i\) is convex and increasing. On the high branch its second derivative is
\(6s g_i''(s^2)+4s^3g_i'''(s^2)\ge0\), and at a positive threshold its first derivative jumps upward.

\begin{center}
\begin{minipage}{0.96\linewidth}
\hrule\medskip
\textsc{Algorithm 1}\quad Newton iteration for the optimal pair bound\\[2pt]
Use the coefficients in \eqref{eq:model} after sign switching.
\begin{enumerate}
\setlength{\itemsep}{2pt}\setlength{\topsep}{2pt}
\item Compute \(q,\theta\). If \(M_{\theta}\succeq0\), return \(h=0,\ w=\theta\).
\item Set \(h=BA\), with
\(B^2=\max\{1,\max_i q_i/A_i^2,\max_i[(JA)_i/(d_i A_i)-1]\}\).
\item Compute \(R=K(h)-Jh\). At a root, return
\(h,\ w_i=(Jh)_i/h_i\). Otherwise solve
\[
 [\diag(K'_{i,+}(h_i))-J]\Delta=R
\]
and replace \(h\) by \(h-\Delta\). Repeat this step.
\end{enumerate}
The iteration returns relaxed means and prices. Check contact before using the recovered contrasts \(\tau_i(h_i^2)\) as a global solution.
\medskip\hrule
\end{minipage}
\end{center}

\begin{theorem}\label{thm:envelopeNewton}
In the nonzero case of Theorem~\ref{thm:contact}, Algorithm 1 is well defined, decreases componentwise to \(\bar h=\sqrt{\hat p}\) and converges at least quadratically once sufficiently close, including at a contact threshold.
\end{theorem}
\begin{proof}
Initially \(K_i(h_i)\ge h_i(d_i+a_i h_i^2)\ge(Jh)_i\).
At a site maximizing \(\bar h_i/A_i\), either \(\bar h_i\le r_i\) or
\(d_i+a_i\bar h_i^2\le(J\bar h)_i/\bar h_i\le(JA)_i/A_i\).
Thus the initial \(h\) dominates \(\bar h\).

Suppose \(h\ge\bar h\) and \(R\ge0\). Write \(M=\diag(K'_{i,+}(h_i))-J\).
Then \(Mh\ge R\), strictly in at least one coordinate since some \(\bar h_i>r_i\). Formula \eqref{eq:laplace} decomposes \(M\) into an edge form and the nonnegative diagonal with entries \((Mh)_i/h_i\). Connectivity makes the sum positive definite. The inverse is nonnegative. Indeed, for \(Mu=b\ge0\), replacing \(u\) by \(|u|\) cannot increase \(u^\top Mu/2-b^\top u\), whose minimizer is unique. Hence \(\Delta\ge0\). The right derivative is a supporting slope, so \(M(h-\bar h)\ge R\), and \(K(h-\Delta)-J(h-\Delta)\ge R-M\Delta=0\). The iterate remains an upper bound.

The limit is a root since increments vanish and \(M\) stays bounded. A positive root gives a minimizer of the convex objective by stationarity. Uniqueness identifies the limit. Each coordinate with \(\bar h_i<r_i\) eventually stays below the threshold. All other coordinates stay on the smooth high extension, including any coordinate with \(\bar h_i=r_i\). On these selected branches the limiting Jacobian is nonsingular by the same edge argument. The local Taylor remainder is quadratic, which proves the assertion.
\end{proof}

A small residual alone need not settle the contact test. At any positive trial point, the prices in \eqref{eq:laplace} give a valid global bound independent of convergence. For a single price put \(\lambda=w-d\). Minimizing over \(y^2\) at fixed contrast \(z\ge0\) leaves
\begin{equation}\label{eq:bisection}
 \tfrac a2 z^4+dz^2-2bz-\frac{(\lambda-3az^2)_+^2}{2a}.
\end{equation}
One candidate has \(y=0\), with \(az^3+dz=b\) and value \(-3az^4/2-dz^2\). The other, when it exists, is the root of
\((d+3\lambda)z-8az^3=b\) on the increasing part within
\(0\le z\le\sqrt{\lambda/(3a)}\), with value
\(12az^4-(d+3\lambda)z^2-\lambda^2/(2a)\). A root on the decreasing part cannot be an interior minimum. The common boundary has zero mean. Bracketing the two roots and rounding the lower values outward yields a certificate with integer arithmetic for dyadic inputs.

\subsection{A second certificate on a restricted region}

For some vertices a diagonal interaction alone forces the mean above a computable threshold. This observation permits global certification even if the price relaxation is inexact. Let \(I=\{i:J_{ii}>\theta_i\}\). For \(i\in I\) let \(\eta_i^2>q_i\) solve \(g_i'(\eta_i^2)=J_{ii}\) and put \(\eta_i=0\) elsewhere. Define
\[
 \kappa_i=\begin{cases}
 J_{ii}+2\eta_i^2g_i''(\eta_i^2),&i\in I,\\
 d_i,&i\notin I,
 \end{cases}
 \qquad M_0=\diag(\kappa)-J .
\]
\begin{proposition}\label{prop:curvature}
Every nonnegative global mean belongs to \(h\ge\eta\). If \(M_0\succ0\), the reduced energy has a unique minimizer there. For any \(h\ge\eta\) and \(t_i=\tau_i(h_i^2)\),
\[
 E(h,t)-E_*\le R^\top M_0^{-1}R,\qquad
 R_i=h_i g_i'(h_i^2)-(Jh)_i .
\]
\end{proposition}
\begin{proof}
For fixed nonnegative neighbors the local function on \(s\ge0\) is \(g_i(s^2)-J_{ii}s^2\) plus a nonincreasing linear term. For \(i\in I\) the former has unique minimum \(\eta_i\) by the envelope description, so no smaller value of \(s\) can be optimal. Beyond that point \(g_i'(s^2)+2s^2g_i''(s^2)\) is increasing. At every other vertex the same expression is at least \(d_i\), since minimizing the jointly convex function \(P_i(s,z)-d_i s^2\) over \(z\) gives a convex function of \(s\). Thus the reduced Hessian dominates \(2M_0\) on the entire box. Minimizing the quadratic lower model with gradient \(2R\) over all increments gives the stated bound.
\end{proof}

\subsection{Two vertices with a provable gap}\label{sec:two}
Let \(m=2,\ a_i=d_i=1,\ b_i=2\), and
\[
 J=\begin{pmatrix}1/2&1/10\\1/10&4\end{pmatrix}.
\]
The common contact square and slope are \(q\simeq1.588872\), \(\theta\simeq2.935687\). The contrast at \(p=1/4\) exceeds \(1/2\), so \(g''(1/4)<0\) and \(q>1/4\). We have \(\theta>1\), while the trial \(p=1,z=1/2\) gives \(\theta\le97/32<4\) by \(g(0)=-5/2\). Thus \(M_{\theta}\not\succeq0\).
At the relaxed optimum \(w_1\ge\theta>1\) implies \(\bar h_1<0.2\bar h_2\), so \(4<w_2<4.02\). Consequently \(\hat p_2>q\) and \(\hat p_2<w_2-1<3.02\). It follows that \(0<\hat p_1<0.1208<q\). Theorem~\ref{thm:contact} proves a strict gap.

\begin{figure}[tb]
\centering
\includegraphics[width=.99\linewidth]{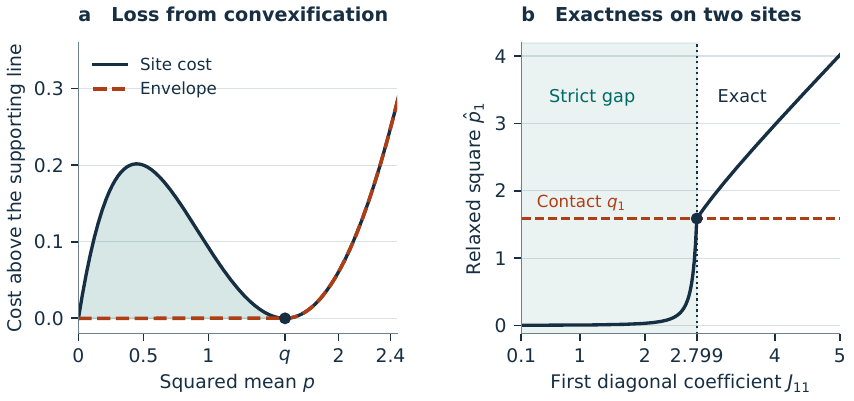}
\caption{Panel a subtracts \(g(0)+\theta p\) from both functions. Panel b varies \(J_{11}\) on a grid of 491 values. Only the first site can fail contact. The vertical line marks the threshold computed from the scalar equations.}\label{fig:env}
\end{figure}

Figure~\ref{fig:env} varies \(J_{11}\) from \(0.1\) to \(5\) with all other data fixed. The first optimal square increases strictly. Indeed comparing the two minimizing inequalities for different diagonal values gives monotonicity. Equality would give a common unique minimizer, contradicting stationarity in that coordinate. The crossover is obtained by taking \(v=\sqrt q\) and solving
\(y[g'(y^2)-4]=v/10\) on the branch \(g'(y^2)>4\). It occurs at \(J_{11}=\theta-y/(10v)\simeq2.799410\).

For \(J_{11}=1/2\), three unrelaxed Newton corrections from the envelope solution give \(h\simeq(0.048555,1.695415)\). Proposition~\ref{prop:curvature} applies with
\[
 M_0\succeq
 \begin{pmatrix}1/2&-1/10\\-1/10&1/4\end{pmatrix}\succ0
\]
because \(\eta_2>1\) and \(g''(1)>1/8\) by \(\tau(1)<0.475\). Using rational enclosures for the residuals, the candidate costs at most \(8.402\times10^{-31}\) above the optimum. For an approximate contrast \(t_i\) in this example, the absolute cubic residual \(s_i\) bounds its distance to \(\tau_i\). The additional energy is at most \(\sum_i s_i^2\) by strong convexity, and the change in \(R_i\) is bounded by \(3h_i s_i(2|t_i|+s_i)\). The inverse of the displayed matrix is nonnegative, so componentwise absolute upper bounds suffice.

A price evaluation by \eqref{eq:bisection} bounds \(L_2\) from below. A chord from zero to a nearby rational square above \(\hat p_1\), with trial contrasts at its endpoints, bounds \(G_1\) from above. Evaluating this chord and the second site at the computed means gives an upper bound on \(L_2\). Exact arithmetic yields
\begin{equation}\label{eq:strictgap}
 0.0035798193330<E_*-L_2<0.0035798193331 .
\end{equation}

The directed test selects \(2\to1\), since \(v_2=0<v_1\). Its effect admits an independent certificate. Write \((x,t,y,s)=(h_1,t_1,h_2,t_2)\). For monomial vectors
\[
 u_1=(1,t,x^2,xy,y^2,t^2)^\top,\quad u_2=(x,y,xt,yt)^\top,
 \quad u_3=(1,s,y^2,s^2)^\top,\quad u_4=(y,ys)^\top,
\]
the accompanying integer matrices \(M_\ell\) satisfy
\[
 E+7.415072124322=10^{-16}\sum_{\ell=1}^4 u_\ell^\top M_\ell u_\ell,
 \qquad M_\ell\succ0 .
\]
The first two blocks represent the single trivariate addition split by parity, and the last two belong to site 2. A log-determinant search generated the matrices. Exact coefficient matching and rational elimination verify the identity and positive definiteness without relying on the numerical search. A rational feasible point then proves that the remaining gap is below \(5.29\times10^{-13}\).

\section{Newton iterations for the original problem}\label{sec:comparison}

We now restrict the coefficients so that four iterations start above the positive minimizer and stay in the same region of strict convexity.

\subsection{A region with exponentially many strict local minima}
Set \(H_i=h_i/A_i,\ T_i=t_i/A_i,\ \beta_i=b_i/(d_i A_i)\), and let
\(C_{ij}=J_{ij}A_j/(d_i A_i)\), \(c_i=C_{ii}\). Where a scalar argument is given, \(T_i(u)\) denotes the contrast minimizing the cost at normalized mean \(u\). In particular,
\[
 T_i(u)^3+(1+3u^2)T_i(u)=\beta_i,\qquad
 f_i(u)=u(1+u^2+3T_i(u)^2).
\]
In this section we write \(E(H,T)\) for the value at \(h_i=A_i H_i,t_i=A_i T_i\). The unrelaxed mean equation is \(f(H)=CH\). Consider
\begin{equation}\label{eq:window}
 29/16\le\beta_i\le2,\qquad 3.125\le c_i\le3.344,\qquad
 \sum_{j\ne i}C_{ij}\le0.162 .
\end{equation}
These inequalities imply \(J\succ0\) by scaling and diagonal dominance. The maximum row sum of \(C\) is \(1+B^2\), with \(1.45<B<1.6\).

\begin{lemma}\label{lem:positive}
Under \eqref{eq:window} each \(q_i<(1.36 A_i)^2\). The global positive means satisfy \(1.36<H_i^*<B\). Algorithm 1 starting at \(H_i^0=B\) stays on the high branch, and hence is ordinary Newton for \(f(H)-CH=0\), followed by exact contrast recovery. We call this iteration paired Newton (PN). At each finite iterate its residual is strictly positive.
\end{lemma}
\begin{proof}
At \(u=1\), \(T_i(1)<0.475\), so \eqref{eq:curv} gives \(g_i''(p)>a_i/8\) for \(p\ge A_i^2\). In units of \(d_i A_i^2\) the trial \(H=1,T=1/2\) costs at most \(97/32\) above the optimized zero mean. Indeed the derivative of this difference in \(\beta_i\) is \(2T_i(0)-1>0\), and its maximum is attained at \(\beta_i=2\). At \(u=1.36\) the cubic gives \(0.27<T_i(u)<0.302\). Hence
\[
 97/32<1+u^2+3T_i(u)^2<3.125 .
\]
By convexity on \(p\ge A_i^2\), the tangent at \(p=(1.36 A_i)^2\) has intercept strictly below \(g_i(0)\). This proves the contact assertion by Lemma~\ref{lem:contact}. In particular \(\theta_i<J_{ii}\). At the relaxed optimum the price is at least \(J_{ii}\), so all means exceed \(1.36 A_i\). At a maximal normalized mean the equation gives \(1+H_i^2+3T_i^2\le1+B^2\). Algorithm 1 therefore starts above the solution. Its initial residual is positive as every \(T_i(B)>0\). The inverse-positive Jacobian gives a strictly positive decrement and strict convexity of \(f_i\) makes the next residual positive.
\end{proof}

For the quantitative estimates below set \(D=1+3(u^2+T^2)\), with \(T=T_i(u)\). Differentiation gives
\[
 f_i'=D-36u^2T^2/D,\qquad
 f_i''=6u+\frac{108uT^2(6u^2-D)}{D^2}
                   -\frac{1296u^3T^4}{D^3}.
\]
On \(1.36\le u\le1.6\) we have \(0.2<T<0.302\),
\(5.72\le1+3u^2-9T^2\le f_i'\le1+3u^2\le8.68\).
Also \(0<f_i''<11.4\), since the second term is bounded above by
\(108(1.6)(0.302)^2(3(1.36)^2-1)/(1+3(1.36)^2)^2\).
Here \((3u^2-1)/(1+3u^2)^2\) decreases on the interval.

\begin{proposition}\label{prop:many}
Under \eqref{eq:window} there are at least \(2^m\) strict local minima with nonzero means. The optimized zero mean is an additional strict local minimum with objective gap at least \((3/32)\sum_i d_i A_i^2\).
\end{proposition}
\begin{proof}
Choose the signs independently and minimize the reduced energy on each box \(1.1\le|H_i|\le1.8\) with the chosen signs. The signed derivative apart from a positive multiplier is at most \(1.1(2.21+3(0.42)^2-3.125)+1.8(0.162)<0\) on the inner face and at least \(1.8(4.24-3.344-0.162)>0\) on the outer face. Here \(T_i(1.1)<0.42\). The minimizer is interior. At that point
\[
 |g_i'(h_i^2)/d_i-c_i|\le1.8(0.162)/1.1,\qquad
 2h_i^2 g_i''(h_i^2)/d_i
 \ge2(1.1)^2[1-18(0.42)^2/4.63]>0.75 .
\]
The reduced Hessian is positive definite by row dominance after positive row scaling. At zero, \(T_i(0)>0.94\), so \(1+3T_i(0)^2>c_i+0.162\) gives the same conclusion. The minimizing contrast is unique for each mean. The trial in Lemma~\ref{lem:positive} with nonnegative means and the favorable edges gives the claimed gap.
\end{proof}

\subsection{A comparison after every update}
We compare four trajectories in exact arithmetic. Full Newton uses the
exact Hessian in the original variables. Block Jacobi Newton uses its
diagonal blocks of size two, one for each pair, and updates all sites
simultaneously. Both take unit steps and retain the resulting contrasts.
Paired Newton instead minimizes over the contrasts after each mean
update. Ordinary DCA linearizes the coupling quadratic. The distinction
between the two Newton trajectories already matters after one step.

\begin{theorem}\label{thm:fourorder}
Suppose the graph is connected, \(m\ge2\), and, after a possible sign
switch, \(C\) is nonnegative with
\[
 3.125\le c_i\le3.344,\qquad
 \sum_{j\ne i}C_{ij}\le0.162,\qquad
 29/16\le\beta_i\le2 .
\]
Start all four methods at \(H_i^0=B,\ T_i^0=T_i(B)\), where
\(B^2=\max_i\sum_j C_{ij}-1\).
For every finite \(k\ge1\), the objective values after \(k\) updates satisfy
\[
 E_* < E_{\mathrm{PN}}^k < E_{\mathrm{full}}^k
     < E_{\mathrm{block}}^k < E_{\mathrm{DCA}}^k .
\]
All four sequences converge to the same positive-mean minimizer.
\end{theorem}
\begin{proof}
Write \(X_i^\pm=H_i\pm T_i\), and denote the vector of minimizing
contrasts at \(H\) by \(\mathcal T(H)=(T_i(H_i))_i\). Use \(X^*\) for the
point associated with \(H^*,\mathcal T(H^*)\). On \(1.36\le u\le1.6\)
the contrast equation gives
\[
 0.2<T_i(u)<0.302,\qquad
 T_i'(u)=\frac{-6u T_i(u)}{1+3(u^2+T_i(u)^2)}\in(-0.45,0).
\]
Thus both \(u\pm T_i(u)\) increase, and the box
\(\mathcal X=[X^*,X^0]\) satisfies
\(1.058\le X_i^-\le1.4\) and \(1.56\le X_i^+\le1.902\).
All inequalities between vectors below are componentwise.

Let \(\Pi\) denote the two-by-two matrix with all entries
equal to \(1/2\), and set
\[
 \mathcal B=C\otimes \Pi,\qquad
 \mathcal B_0=\diag(c_i)\otimes \Pi,\qquad
 F_i^\pm(X)=X_i^\pm+(X_i^\pm)^3\mp\beta_i-(CH)_i .
\]
The gradient with respect to \(X\) is \(\mathcal W F(X)\), where
\(\mathcal W=\diag(d_i A_i^2)\otimes I_2\).
With \(D=\diag(1+3X_j^2)\) over the \(2m\) coordinates, put
\(M=D-\mathcal B\) and \(Q=D-\mathcal B_0\).
The full and block updates have the form
\(N_U(X)=X-\Delta\), \(U\Delta=F(X)\), with \(U=M\) and \(U=Q\),
respectively. Both matrices have nonpositive off-diagonals and a row
dominance margin at least \(1+3(1.058)^2-3.506>0.85\).
Their inverses are nonnegative, with strictly positive diagonals.
The Hessian \(\mathcal W M\) is symmetric positive definite on the box.

Initially \(F_i^\pm(X^0)\ge3B T_i(B)^2>0\). For any
\(X\in\mathcal X\) with \(F(X)>0\), we have \(\Delta>0\).
Convexity of each component of \(F\) on the box gives
\[
 U(X-X^*)\ge M(X-X^*)\ge F(X).
\]
Hence \(Y=N_U(X)\ge X^*\). The cubic expansion, with powers and
products of vectors taken entrywise, gives
\[
 F(Y)=(U-M)\Delta+(3X-\Delta)\Delta^2>0 .
\]
Thus both methods remain in the box with positive residuals.

For \(X\le Z\) in the box with positive residuals, the identity
\begin{align*}
 U(Z)\big[N_U(Z)-N_U(X)\big]
 &=U(Z)(Z-X)-[F(Z)-F(X)]\\
 &\quad+[U(Z)-U(X)]\big[X-N_U(X)\big]
\end{align*}
has a nonnegative right side by convexity and monotonicity of the
diagonal entries. Both maps therefore preserve order on these points.
Moreover \(N_Q(X)-N_M(X)=M^{-1}(\mathcal B-\mathcal B_0)Q^{-1}F(X)>0\),
since every site has a neighbor. Induction gives
\(X_{\mathrm{full}}^k<X_{\mathrm{block}}^k\) for \(k\ge1\).

The DCA proposal \(Z\) from \(X\) solves
\(Z_i^\pm+(Z_i^\pm)^3=\pm\beta_i+(CH)_i\).
This map preserves order, fixes \(X^*\) and decreases from \(X^0\).
For either Newton proposal \(Y=X-\Delta\), its discrepancy in the
DCA equation is
\[
 F(Y)-\mathcal B\Delta
     =(3X-\Delta)\Delta^2-(D-U)\Delta .
\]
Here \((D-U)\Delta\ge1.5625\Delta\).
We have \(\Delta_i^+\le X_i^{0,+}-X_i^{*,+}\le0.24\)
because \(T_i\) decreases, and \(\Delta_i^-\le1.4-1.058=0.342\).
Consequently \(3X_j\Delta_j\le
\max\{3(1.902)(0.24),3(1.4)(0.342)\}<1.5625\).
The discrepancy is strictly negative. Thus \(Y<Z\), and induction
gives \(X_{\mathrm{block}}^k<X_{\mathrm{DCA}}^k\).
The corresponding objective comparisons are strict by convexity on
\(\mathcal X\) and positivity of the gradient at each smaller point.

In the full Newton iteration let
\[
 R=H(1+H^2+3T^2)-CH,\quad
 S=T(1+3H^2+T^2)-\beta,\quad
 L=1+3H^2+3T^2,\quad \alpha=6HT/L .
\]
These residuals are respectively the half-sum and half-difference
of \(F^+\) and \(F^-\). Write the update as \((H-\delta,T+\eta)\).
Both original coordinates decrease, so \(0<\delta\le0.24\) and
\(|\eta|<\delta\). We claim that \(0.2<T\le\mathcal T(H)\) throughout,
strictly below \(\mathcal T(H)\) after the first step. Initially \(S=0\).
If the claim holds at the current iterate then \(S\le0\), and the
second Newton equation gives \(\eta=\alpha\delta-S/L\).
Since \(\alpha>0.18\) on this range, each ratio \(r=\eta_i/\delta_i\)
lies in \([0.18,1]\). The exact expansion at site \(i\) gives
\begin{align*}
 \frac{S_i^{\mathrm{new}}}{\delta_i^2}
 &=3T_i(1+r^2)-6H_i r+\delta_i(r^3+3r)\\
 &\le0.906(1+r^2)-8.16r+0.24(r^3+3r)<0 .
\end{align*}
The last polynomial decreases on this interval and is negative at
\(0.18\). Since \(\eta>0\), the claim follows by induction.

Eliminating the contrast increment in the Newton system gives
\[
 \bigl[\diag(w)-C\bigr]\delta=\widehat{R},\quad
 w_i=L_i-\frac{36H_i^2T_i^2}{L_i},\quad
 \widehat{R}_i=R_i-\alpha_i S_i>0 .
\]
At fixed \(H_i\), as \(T_i\) increases to \(\mathcal T_i(H)\),
\[
 \frac{\partial\widehat{R}_i}{\partial T_i}
 =-S_i\frac{\partial\alpha_i}{\partial T_i}\ge0,\qquad
 \frac{\partial w_i}{\partial T_i}
 =6T_i\left(1-\frac{12H_i^2(1+3H_i^2)}{L_i^2}\right)<0 .
\]
Indeed \(1+3H_i^2>3T_i^2\), and
\(12(1.36)^2(1+3(1.36)^2)>(1+3(1.6)^2+3(0.302)^2)^2\).
At the minimizing contrast the right side is \(f(H)-CH\)
and \(w_i=f_i'(H_i)\). Therefore
\[
 [\diag(f_i'(H_i))-C]\delta
 \le\widehat{R}\le f(H)-CH .
\]
The reduced Jacobian is inverse positive. The full Newton decrement
in the mean is consequently no larger than the paired Newton decrement
from that same mean. Moreover the full Newton means have strictly
positive reduced residuals. The order-preservation identity above
applies also to the reduced Newton map, since each \(f_i\) is convex
on the interval. This proves \(H_{\mathrm{PN}}^k\le H_{\mathrm{full}}^k\).
The reduced energy is convex there and has positive gradient at
\(H_{\mathrm{PN}}^k\). Replacing the full iterate's contrast by its unique minimizer lowers
its energy strictly, proving \(E_{\mathrm{PN}}^k<E_{\mathrm{full}}^k\)
for \(k\ge1\). The paired Newton residual remains strictly positive by
strict convexity of \(f_i\), excluding finite termination.

Finally, each DCA update has minimizing contrasts and
\(f(H^{k+1})=CH^k\). As \(f_i'\ge5.72\) on the interval, the mean
error contracts in the maximum norm by a factor at most \(3.506/5.72\).
The coordinate comparisons imply convergence of both full-space
methods. Paired Newton converges by the monotone iteration result.
\end{proof}

\begin{corollary}\label{cor:nested}
Partition the vertices, retain the Hessian couplings within each group and solve the resulting Newton systems in parallel. At any positive update the energy lies between full and block Jacobi Newton. Merging groups cannot increase that energy.
\end{corollary}
\begin{proof}
Write \(U=D-\mathcal A\), where \(\mathcal A\) retains precisely the within-group entries of \(\mathcal B\). Then \(M\le U\le Q\) entrywise. The positive-residual and order-preservation arguments of Theorem~\ref{thm:fourorder} apply unchanged. If \(\mathcal A_1\le\mathcal A_2\), then
\(U_2^{-1}-U_1^{-1}=U_2^{-1}(\mathcal A_2-\mathcal A_1)U_1^{-1}\ge0\).
Induction and positive gradients give the result.
\end{proof}

\subsection{How far apart are the trajectories?}

\begin{theorem}\label{thm:errorratios}
Under the hypotheses of Theorem~\ref{thm:fourorder}, at each \(k\ge1\)
the paired Newton objective error satisfies
\[
  E_{\mathrm{PN}}^k-E_*
  \le \min\big\{0.48(E_{\mathrm{DCA}}^k-E_*),\,
                    0.988(E_{\mathrm{full}}^k-E_*)\big\}.
\]
\end{theorem}
\begin{proof}
Use the weighted inner product with weights \(d_i A_i^2\), writing
\(\langle\cdot,\cdot\rangle_w\) and \(\|\cdot\|_w\).
The reduced objective \(\mathcal R(H)=E(H,\mathcal T(H))\) has weighted
gradient \(2r(H)\), where \(r(H)=f(H)-CH\).
Its weighted Hessian is \(2[\diag(f_i'(H_i))-C]\), self-adjoint
in this inner product. The row dominance margin gives strong convexity
with modulus \(2\mu\), where \(\mu=5.72-3.506=2.214\).
Completing the square in the strong convexity inequality yields
\[
 \mathcal R(Y)-E_*\le\|r(Y)\|_w^2/\mu .
\]

For a paired Newton step \(H\mapsto Y=H-\delta\) we first show
\(\|\delta\|_\infty\le0.2\). At initialization let \(u=B^2\).
If all \(T_i(B)\le t\), then
\(f_i'(B)\ge1+3u-9t^2\). As the largest row sum of \(C\)
is \(1+u\), row dominance gives
\[
 \|\delta^0\|_\infty\le
 \frac{\sqrt u\,(u-2.125+3t^2)}{2u-9t^2}.
\]
For \(2.125\le u\le2.4\) use \(t=0.272\), and for
\(2.4\le u\le2.506\) use \(t=0.244\), by \(T_i(B)\le2/(1+3u)\).
For either fixed \(t\) the displayed bound increases with \(u\),
and the two right endpoints give bounds below \(0.187\) and \(0.198\),
respectively. The first new residual satisfies
\(0<r_i(Y)\le5.7(\delta_i^0)^2\) by Taylor's formula.
The mean-value Jacobian between \(H^*\) and \(Y\) has row margin
at least \(\mu\), so
\(\|Y-H^*\|_\infty\le5.7(0.2)^2/\mu<0.103\).
Monotonicity toward \(H^*\) bounds every subsequent decrement.

Thus \(0<r_i(Y)\le5.7\delta_i^2\le1.14\delta_i\) at every step.
Let \(Z\) be the DCA mean after the corresponding update from its own
trajectory. Its previous mean is at least \(H\) by
Theorem~\ref{thm:fourorder}. It follows that
\[
 f(Z)-f(Y)\ge C\delta-r(Y)
 \ge(3.125/1.14-1)r(Y).
\]
Since \(f_i'\le8.68\), we have \(Z-Y\ge\eta r(Y)\) for
\(\eta=(3.125/1.14-1)/8.68\). Consequently
\begin{align*}
 \mathcal R(Z)-\mathcal R(Y)
 &\ge2\langle r(Y),Z-Y\rangle_w+\mu\|Z-Y\|_w^2\\
 &\ge(2\eta+\mu\eta^2)\|r(Y)\|_w^2 .
\end{align*}
The resulting error ratio is at most \((1+\mu\eta)^{-2}<0.48\).

Consider one full Newton update in the notation of
Theorem~\ref{thm:fourorder}. Suppress the site index and set
\(q=T/H,\ v=\delta/(3H),\ \zeta =\eta/\delta\), where \(\eta\)
denotes the contrast increment in that theorem.
Then \(v<0.059\), and \(1>\zeta \ge6HT/L\ge1.62q\).
Also \(\zeta >0.21\), since \(6HT/L\) decreases with \(H\) and increases
with \(T\) on the box \(1.36\le H\le1.6,\ 0.2\le T\le0.302\).
From the cubic expansion of the new residuals,
\[
 \frac{F^+_{\rm new}}{F^-_{\rm new}}
 =\frac{1+q-v(1-\zeta )}{1-q-v(1+\zeta )}
   \left(\frac{1-\zeta }{1+\zeta }\right)^2
 \le\frac{1+0.72\zeta }{1-0.72\zeta }
   \left(\frac{1-\zeta }{1+\zeta }\right)^2<0.60 .
\]
Indeed \((q+v\zeta )/(1-v)\le0.72\zeta \), and the last expression decreases
from a value below \(0.58\) at \(\zeta =0.21\).
Thus the half-sum and half-difference at the new point satisfy
\(R_{\rm new}\le4|S_{\rm new}|\).

Write \(V,U\) for the new mean and contrast vectors.
While raising \(U_i\) to \(\mathcal T_i(V)\) at fixed \(V\), the derivative
of the mean residual with respect to the contrast residual is
\(6V_iT_i/L_i<0.45\). Hence \(0<r(V)\le4.45|S_{\rm new}|\).
The second derivative of the site energy in its normalized contrast,
divided by \(d_i A_i^2\), is \(2L_i<18\) throughout this segment.
Moving the contrast by \(-S_{\rm new}/9\) stays in the segment
and decreases the objective by at least \(\|S_{\rm new}\|_w^2/9\).
It follows that
\[
 \mathcal R(V)-E_*\le\frac{4.45^2}{\mu}\|S_{\rm new}\|_w^2
 \le81\,[E(V,U)-\mathcal R(V)] .
\]
The mean comparison in Theorem~\ref{thm:fourorder} gives
\(E_{\mathrm{PN}}^k\le\mathcal R(V)\) at this same update.
The second claimed factor follows from \(81/82<0.988\).
\end{proof}

\begin{theorem}\label{thm:blockgap}
Under the hypotheses of Theorem~\ref{thm:fourorder}, for every \(k\ge1\),
\[
 E_{\mathrm{block}}^k-E_* \le 0.90(E_{\mathrm{DCA}}^k-E_*).
\]
\end{theorem}
\begin{proof}
Consider a block update \(Y=X-\Delta\). Let \(\delta_i\) be the mean
of \(\Delta_i^+,\Delta_i^-\) and let \(p_i^+=p_i^-=\delta_i\).
We first bound the cubic remainder \(b=(3X-\Delta)\Delta^2\)
componentwise by \(1.5p\).

Initially the contrast residual vanishes. Eliminating the contrast
increments from the first site solves therefore gives
\[
  \diag(f_i'(B)-c_i)\,\delta^0
    =f(H^0)-CH^0 .
\]
The paired Newton decrement \(d^0\) instead uses the whole reduced
Jacobian. As \(\|d^0\|_\infty\le0.2\) by the proof of
Theorem~\ref{thm:errorratios}, subtraction gives
\[
 0\le d_i^0-\delta_i^0
 \le 0.162(0.2)/(5.72-3.344)<0.014 .
\]
The first paired Newton mean error is below \(0.077\), by the estimate
\(5.7(B-1.36)^2/(2B^2-0.821)\) from the initial row margin.
Thus \(\delta_i^0\le0.2\) and every later \(\delta_i\) is at most
\(0.091\) by monotonicity of the block means.

The contrast equation in each block solve is identical to that of
full Newton. The same induction on \(S\) as in
Theorem~\ref{thm:fourorder} gives a positive contrast increment, so
\(\Delta_i^+\le\delta_i\) and \(\Delta_i^-\le2\delta_i\).
Consequently \(b_i^+\le3(1.902)(0.2)\delta_i\).
At initialization the contrast increment is
\(\alpha_i\delta_i\) with
\(\alpha_i\le6B(0.272)/(1+3B^2)<0.33\),
so \(b_i^-\le4.2(1.33)^2(0.2)\delta_i<1.5\delta_i\).
At later updates
\(b_i^-\le(4.2-2\delta_i)(2\delta_i)^2\le1.5\delta_i\),
since \(0\le\delta_i\le0.091\). This proves the claimed remainder bound.

Write \(Z\) for the corresponding DCA iterate. Its preceding point
dominates \(X\), hence for the componentwise map \(a(x)=x+x^3\)
we have \(a(Z)-a(Y)\ge\mathcal B_0\Delta-b\ge1.625p\).
As \(a'\le12\), this gives \(Z-Y\ge0.135p\).
Use the norm and inner product induced by \(\mathcal W\).
The matrix \(\mathcal B-\mathcal B_0\) is self-adjoint in this norm
and has operator norm at most \(0.162\) by its row sums. Since
\(F(Y)=b+(\mathcal B-\mathcal B_0)p\), Young's inequality yields
\begin{align*}
 \|F(Y)\|_{\mathcal W}^2
 &\le \tfrac43\|b\|_{\mathcal W}^2
       +4(0.162)^2\|p\|_{\mathcal W}^2\\
 &\le 2\langle F(Y),p\rangle_{\mathcal W}
       +0.105\|p\|_{\mathcal W}^2 .
\end{align*}
Here we used \(0\le b\le1.5p\) and \(b\le F(Y)\).
The full objective has weighted strong convexity modulus \(0.85\)
on the box. Therefore
\begin{align*}
 E(Z)-E(Y)
 &\ge0.135\langle F(Y),p\rangle_{\mathcal W}
       +0.425(0.135)^2\|p\|_{\mathcal W}^2\\
 &\ge0.0675\|F(Y)\|_{\mathcal W}^2
 \ge0.0675(1.7)[E(Y)-E_*].
\end{align*}
The result follows since \(1/(1+0.0675(1.7))<0.90\).
\end{proof}

\begin{theorem}\label{thm:fourrates}
Under the hypotheses of Theorem~\ref{thm:fourorder}, suppose also that
\(15/16\le A_i\le17/16\) and \(7/8\le d_i\le9/8\).
Let \(N\) count updates to objective error at most \(\varepsilon\),
excluding initialization. As \(m/\varepsilon\to\infty\),
\begin{align*}
 N_{\mathrm{PN}},\,N_{\mathrm{full}}&\in
       \Theta\big(\log\log(m/\varepsilon)\big),\\
 N_{\mathrm{DCA}}&\in\Theta\big(\log(m/\varepsilon)\big),\qquad
 N_{\mathrm{block}}\in O\big(\log(m/\varepsilon)\big).
\end{align*}
The block Jacobi bound is also of matching logarithmic order if
\(\min_i\sum_{j\ne i}C_{ij}\ge\rho>0\) uniformly.
At \(m=4096\) and \(\varepsilon=10^{-6}\), paired Newton needs at most
four updates and ordinary DCA needs at least eight.
\end{theorem}
\begin{proof}
Put \(w_-=(7/8)(15/16)^2,\ w_+=(9/8)(17/16)^2\).
The reduced Hessian is
\[2\diag(d_i A_i^2)[\diag(f_i'(H_i))-C].\]
Since \(5.72\le f_i'\le8.68\), row dominance and positive
semidefiniteness of \(\diag(d_i A_i^2)C\) give the bounds
\[
 w_-(5.72-3.506)\|e\|_2^2
 \le E(H,\mathcal T(H))-E_*
 \le 8.68w_+\|e\|_2^2\le12m\|e\|_\infty^2 ,
 \qquad e=H-H^* .
\]
Here \(E(H,\mathcal T(H))\) denotes the energy in normalized coordinates.
The analogous bounds in \(X\) follow from the full Hessian in
Theorem~\ref{thm:fourorder}, with constants \(0.85w_-/2\) and
\(12w_+/2\) multiplying the squared Euclidean error.

For every site the initial mean error exceeds \(0.02\), since
\[
 8.68e_i^0\ge f_i(B)-B\sum_j C_{ij}
 \ge3B T_i(B)^2>3(1.45)(0.2)^2.
\]
For DCA the mean value theorem gives
\(e_i^{k+1}\ge c_i e_i^k/8.68\ge0.36 e_i^k\).
Together with the contraction from Theorem~\ref{thm:fourorder},
this proves both DCA bounds and the upper bound for block Jacobi.
For the latter method, set \(v=X-X^*\) and let \(v^+\) denote
the error after a step. Convexity yields
\(Qv^+\ge(\mathcal B-\mathcal B_0)v\).
The diagonal of \(Q^{-1}\) is at least \(1/12\) because
\(Q\le D\) entrywise and \(D_{jj}<12\).
Thus \(\min_j v_j^+\ge(\rho/12)\min_j v_j\).
Initially \(\min_j v_j^0>0.01\) by \(|T_i'|<0.45\).
This gives the claimed lower bound when \(\rho\) is fixed.

For paired Newton, let \(M_r=\diag(f_i'(H_i))-C\).
On the comparison interval \(1.02\le f_i''\le11.4\).
The lower bound follows from
\(f_i''(u)\ge 6u g_i''(A_i^2 u^2)/a_i\ge6(1.36)/8\).
Taylor's formula at the current iterate gives, componentwise,
\[
 0.51e_i^2\le(M_r e^+)_i\le5.7e_i^2 .
\]
Each diagonal entry of \(M_r^{-1}\) is at least \(1/8.68\),
and \(\|M_r^{-1}\|_\infty\le1/(5.72-3.506)\). Hence
\[
 0.05e_i^2\le e_i^+,\qquad
 \|e^+\|_\infty\le2.6\|e\|_\infty^2 .
\]
Iteration gives
\((0.001)^{2^k}/0.05\le e_i^k\le(0.624)^{2^k}/2.6\),
since \(\|e^0\|_\infty\le0.24\).
Substitution into the energy bounds proves both orders for paired
Newton. Its lower bound transfers to full Newton by the strict
comparison. For full Newton the cubic remainder gives
\(\|v^+\|_\infty\le[3(1.902)/0.85]\|v\|_\infty^2\).
The componentwise DCA comparison and uniform geometric contraction
bound the number of updates required to reach \(\|v\|_\infty<1/14\)
independently of \(m\). Repeated squaring proves the upper bound.

For the finite comparison, at initialization
\(f_i'(B)\ge1+3B^2-9(0.302)^2\), and the largest row sum of \(C\)
is \(1+B^2\). Thus
\[
 \|e^1_{\mathrm{PN}}\|_\infty\le
 \frac{5.7(B-1.36)^2}{2B^2-0.821}<0.077 ,
\]
where the ratio increases up to \(B=1.6\).
At \(m=4096\), the fourth paired Newton error in objective is at
most \(12m[(2.6\cdot0.077)^8/2.6]^2<10^{-6}\).
The seventh DCA error is at least
\(w_-(5.72-3.506)m(0.02\cdot0.36^7)^2>1.7\times10^{-6}\).
\end{proof}

\subsection{Computational cost and a limit to the comparison}
The update counts use exact real arithmetic and unit-cost scalar cubic solutions. In physical coordinates the reduced Jacobian is a diagonal matrix minus \(J\). Eliminating the contrast steps of full Newton gives the same sparsity pattern. Given an elimination ordering of width \(w\), each pivot has at most \(w\) remaining neighbors after fill. The corresponding outer product has at most \(w^2\) entries. Thus a direct solve takes \(O(m(w+1)^2)\) arithmetic and \(O(m(w+1))\) storage. This includes paths and trees at width one and any fixed-width family given the ordering. It excludes the cost of finding an ordering. On a general graph with edge set \(\mathcal E\), block Jacobi Newton and DCA cost \(O(m+|\mathcal E|)\) per update. The dense worst case for the direct solve is cubic. Rational verification has a separate bit cost.

Let \(j_i=J_{ii}\), \(L_i=d_i+3a_i(h_i^2+t_i^2)\), \(D_i=6a_i h_i t_i\),
\[
 Q_i=h_i[d_i+a_i(h_i^2+3t_i^2)]-(Jh)_i,\qquad
 Z_i=t_i[d_i+a_i(t_i^2+3h_i^2)]-b_i .
\]
The block update in original units is
\begin{equation}\label{eq:block}
 \begin{pmatrix}h_i\\t_i\end{pmatrix}^{+}
 =\begin{pmatrix}h_i\\t_i\end{pmatrix}
 -\frac{\begin{pmatrix}L_i&-D_i\\-D_i&L_i-j_i\end{pmatrix}
             \begin{pmatrix}Q_i\\Z_i\end{pmatrix}}
        {(L_i-j_i)L_i-D_i^2}.
\end{equation}
Every vertex reads the same old vector of means. This keeps all edges in the residual, uses one division per pair and avoids triangular substitution. We denote this implementation by Block in the tables.

Exact ray minimization after a DCA step can reverse the order in
Theorem~\ref{thm:fourorder}. Take two identical sites with
\(a_i=d_i=1,\ b_i=2,\ J_{ii}=25/8,\ J_{12}=J_{21}=1/16\).
By symmetry the per-site energy is
\[
 e(h,t)=\tfrac12(h^4+6h^2t^2+t^4)+h^2+t^2-4t-jh^2,
 \qquad j=51/16 .
\]
Let \(z_0=(h_0,t_0)\), with \(h_0=\sqrt{35}/4\) and
\(t_0=T_i(h_0)\). For the first DCA proposal \(z_D\), the two original
coordinates solve \(x_\pm^3+x_\pm=jh_0\pm2\). For the first paired
Newton proposal \(z_P\), the mean is
\(h_0-[f_i(h_0)-jh_0]/[f_i'(h_0)-j]\) and its contrast is minimized.
The point \(2z_D-z_0\) belongs to the forward ray from \(z_D\).
Rational interval evaluation gives
\[
 -2.944856<e(2z_D-z_0)<-2.944855
 <-2.944577<e(z_P)<-2.944576 .
\]
For reproducibility, the supplementary script
\texttt{verify\_boundary.py} brackets the square root and every positive
cubic root on a dyadic grid of spacing \(2^{-64}\), then propagates
rational endpoints. The exact ray minimum is at least as favorable as
this trial. Hence a strict ordering against ordinary DCA does not extend
to its exact-ray boosted variant.

\section{Computational comparisons}\label{sec:experiments}
\subsection{Data and common stopping rules}\label{sec:protocol}

For each \(m\in\{16,64,256,1024,4096\}\) we generated 20 synthetic paths. In the first twelve, four development cases and eight fresh draws, \(256(d,A,\beta,c,e)\) has independent uniform integer entries on
\[
 [224,288],\quad [240,272],\quad [464,512],\quad [800,856],\quad [2,16],
\]
where \(e_i=J_{i,i+1}\). In two more paths each parameter independently takes either endpoint. In another two, odd sites take the lower endpoints for \(d,e\) and the upper endpoints for \(A,\beta\), with the choices reversed at even sites. The diagonal \(c\) alternates from low to high in one path and from high to low in the other. The last four paths have constant or nearly constant coefficients. We set \(a=d/A^2,\ b=dA\beta,\ J_{ii}=dc\). The generator satisfies \eqref{eq:window} in real arithmetic. The certificates use the stored binary values, including the rounding of endpoint ratios.

We used six single-threaded C++17 implementations, compiled with GCC 14.2 at optimization level 3, native instruction selection and floating-point contraction disabled. The host reported an AMD EPYC 9V45 processor. The ordinary and boosted algorithms use the same tangent solution. The boosted iteration minimizes the quartic along the forward ray from the tangent solution by testing the endpoint and the real stationary candidates in floating point. We use the search idea in \cite{ray} with our own splitting. A third control applies depth-one Anderson extrapolation \cite{AA} to DCA, fitting the mean residual and restarting on an objective increase. The other three methods are PN, full Newton using a tridiagonal Schur complement, and \eqref{eq:block}. Scalar response calculations start from the previous solution with four Newton corrections and a guarded fallback. All algorithms evaluate the accepted objective at every update.

Each case uses one warm-up followed by 18 timed batches per method, rotating the order. The C++ steady clock measures \(4096/m\) complete solves in each batch. Division by that count yields one observation. We take the median per case and method, then divide each control's median by the corresponding block median. Repeated inputs favor cache reuse, most strongly for the smallest cases. The timings are descriptive and hardware dependent.

In the first protocol all methods receive the same \(BA\) with minimizing contrasts and the scalar target \(L+0.999\times10^{-6}\). Here \(L\) is a rational lower bound from an independent calculation using \eqref{eq:bisection}. It enters only the stopping decision. The timer excludes both initialization and calculation of \(L\). This experiment measures time to a common objective level.

In the second protocol each solver receives only the coefficients. All methods validate the inputs, construct the starting point and test each iterate, including the initial point. For \(x_i^\pm\ge1.05 A_i\), the smallest eigenvalue of the Hessian in the original coordinates is at least
\[
 0.85[1+3(1.05)^2-3.55]>0.64
\]
whenever \(d_i\ge0.85\) and \(\sum_j J_{ij}/d_i\le3.55\), by row dominance. This convex region contains a global minimizer by the positive-branch argument. The implementation uses relaxed coefficient guards and directly checks membership. Since the two gradient entries are \(Q_i\pm Z_i\), strong convexity on the region implies
\[
 E-E_*\le\frac{\sum_i(Q_i^2+Z_i^2)}{0.64}.
\]
The floating-point threshold is \(5.9\times10^{-7}\) on the numerator. The rounding allowances and the slightly widened positive-branch test are given in Online Resource 1. In both protocols we separately recomputed every endpoint objective by integer arithmetic and compared it against a rational global lower bound. This independent replay is outside the clocks.

\begin{table}[tb]
\centering
\caption{On each of the 100 paths we divided each method's median time by that of block Jacobi Newton. Ratios above one favor the block method. The last column counts accepted steps under the second protocol.}\label{tab:ratios}
\small
\begin{tabular*}{\linewidth}{@{\extracolsep{\fill}}lrrrrr@{}}
\toprule
 & \multicolumn{2}{c}{Supplied target}&\multicolumn{2}{c}{Initialization and test}&Median\\
\cmidrule(lr){2-3}\cmidrule(lr){4-5}
Method&Median&Range&Median&Range&updates\\
\midrule
DCA&17.83&14.17--24.20&7.66&6.64--9.48&13\\
Boosted DCA&10.55&5.26--13.84&4.53&2.39--6.12&5\\
Anderson DCA&9.29&5.37--13.19&4.48&2.48--5.71&6\\
Paired Newton&4.39&2.96--4.90&1.95&1.61--2.40&3\\
Full Newton&2.73&1.88--3.01&1.46&1.25--1.77&3\\
Block Jacobi Newton&1.00&1.00--1.00&1.00&1.00--1.00&4\\
\bottomrule
\end{tabular*}
\end{table}
\begin{figure}[tb]
\centering\includegraphics[width=.99\linewidth]{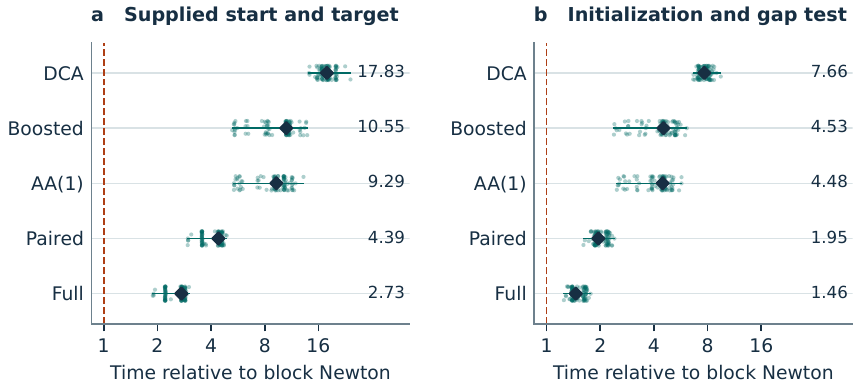}
\caption{Each point is a ratio for one path. Diamonds and the numbers on the right give medians. The vertical line marks equal elapsed time. All methods attained the tolerance on all paths.}\label{fig:ratios}
\end{figure}

\subsection{Elapsed time and accuracy}
Block Jacobi Newton was fastest on all 100 paths under each protocol (Table~\ref{tab:ratios} and Fig.~\ref{fig:ratios}). In the second protocol the largest verified error bound among the 600 outputs was below \(1.99\times10^{-7}\). The corresponding maximum with the supplied target was below \(9.967\times10^{-7}\). At 8192 variables the respective median times including initialization and the test were \(0.187\) ms for Block, \(0.263\) ms for full Newton, \(0.354\) ms for PN, \(0.918\) ms for Anderson DCA, \(0.968\) ms for boosted DCA and \(1.549\) ms for ordinary DCA. On the 40 fresh paths alone the median ratios to Block were \(7.74\) and \(4.63\) for ordinary and boosted DCA.

The block update usually needed one more iteration than full Newton. On these paths, omitting the forward and backward substitutions saved more time than the additional update cost. The common residual criterion can require additional updates after the objective error falls below tolerance.

\subsection{Hybrid controls and nonpath graphs}
A separate run compared Block with seven combinations and ordinary DCA on the same inputs, with the second stopping rule. One DCA update followed by full Newton, PN or Block had median time ratios to Block of \(1.95,\ 2.54,\ 1.44\), respectively. Alternating DCA with those three rules gave \(2.56,\ 2.98,\ 2.48\). One PN update followed by DCA gave \(6.81\). Block was fastest in all 100 cases in this run. Every one of the 900 returned solutions passed exact replay, with gap below \(2.039\times10^{-7}\).

To relate the hybrid updates to Newton iteration, let the DCA response \(Y=T(X)\) in physical coordinates satisfy \(\nabla g(Y)=KX\), where \(g\) is the convex part and \(K=J\otimes\Pi\). Put \(D_Y=\nabla^2g(Y)\). Since \(T'(X)=D_Y^{-1}K\), a Newton step for \(X-T(X)=0\) gives
\[
 X-(I-D_Y^{-1}K)^{-1}(X-Y)
 =Y-(D_Y-K)^{-1}K(X-Y).
\]
The right side is a full Newton step at the DCA candidate. The alternating control checks termination at both stages.

We also generated 36 heterogeneous networks, spanning grids, stars and random sparse graphs, at \(m=64,256,1024\). Eighteen used a balanced pattern of negative edges. For each topology and size we targeted maximum normalized neighbor sums of \(0.05,0.10,0.15,1.50\). The 27 cases at the three lower coupling levels fall under \eqref{eq:window}. The other nine are stronger-coupling tests. We used sparse direct solves and compared PN with ordinary DCA, without timing the Python implementations. We evaluated all stored objectives using integer arithmetic. If \(L\le E_*\le U\), we certify a first crossing when \(E_k-L\le10^{-6}\) with \(E_j-U>10^{-6}\) at every earlier iterate. These tests resolved all first crossings. For the 27 cases in the window, PN required three updates and DCA required 11--13. For the nine remaining cases, the counts were 3--4 and 10--15. PN had smaller energy at all 434 matched positive updates through the DCA crossing.

\subsection{Coupling strength and time per solve}\label{sec:sweep}

To vary interaction strength independently of the fields, we used \(a_i=d_i=1\), \(J_{ii}=13/4\) and \(J_{i,i+1}=\gamma/2\) on paths of lengths \(64,256,1024\). For each length we held five independent field vectors fixed across the five values of \(\gamma\). Each \(256b_i\) was uniform on the integers from 464 through 512. The maximum off-diagonal row sum is \(\gamma\) and \(J\) remains positive definite. The starting vector and externally supplied objective target follow Section~\ref{sec:protocol}. We used the same C++ kernels on a single Intel Xeon Platinum 8573C core with \(8192/m\) solves per batch. Rational replay gave an error below \(8.88\times10^{-7}\) for all 225 endpoints.

\begin{table}[tb]
\centering
\caption{Each row reports medians over 15 cases at one coupling strength. We divided each method's time by the block Jacobi time on the same case before taking the median.}\label{tab:sweep}
\small
\begin{tabular}{@{}rrrrrr@{}}
\toprule
&\multicolumn{3}{c}{Updates}&\multicolumn{2}{c}{Time ratio}\\
\cmidrule(lr){2-4}\cmidrule(lr){5-6}
\(\gamma\)&PN&Full&Block&PN/Block&Full/Block\\
\midrule
0.125&2&3&3&3.49&2.96\\
0.750&3&3&4&3.58&2.30\\
1.500&3&3&4&3.49&2.20\\
2.250&3&3&5&2.93&1.88\\
3.000&3&3&5&2.77&1.85\\
\bottomrule
\end{tabular}
\end{table}

The median number of block updates rose from three to five. Full Newton required a median of three throughout. Its time relative to the block method fell from \(2.96\) to \(1.85\) (Table~\ref{tab:sweep}). Block Jacobi remained faster on all 75 paths at this tolerance. The path structure fixes the cost of tridiagonal elimination per vertex as the coupling varies.

\subsection{Selecting blocks on connected networks}\label{sec:scale}

Consider \(m=2n\) vertices from Theorem~\ref{thm:sharp}. The anchors form a path of edge weight \(1/32\) in \eqref{eq:sparse-price}. Each has a distinct partner \(j\) with matching weight \(1/4\) and \(x_j=j/(4n)\). All matching arcs towards partners pass the strict improvement test. To evaluate the choice among them, we ranked the arcs by \(x_j\) and compared the first and last \(k\) in this ranking.

For each selected arc we bounded the minimum of
\(R_i+R_j+(z_i-z_j)^2/4\) in two ways. The first uses the Gram matrices from Section~\ref{sec:two} with the partner as the vertex carrying the contrast in the triple. A logarithmic barrier search followed by rational projection produces a feasible certificate for the semidefinite program (SDP). The second uses spatial subdivision with the price and Taylor bounds of Section~\ref{sec:spatial}. In normalized coordinates the box \([0,2]^2\) suffices. At the larger mean \(z\ge2\), the site derivative is positive since \(d_l+\hat p_l z^2>w_l\), and the edge derivative is nonnegative. Both methods use the same local trial point and require a gap at most \(10^{-7}\) per edge.

We sum the certified local bounds, assigning zero to unused residuals and edge squares. Let \(G\) be the resulting gain over \(L_2\). Evaluating the assembled trial point, including all links between anchors, gives a feasible value \(U\). The ratio \(G/(U-L_2)\) bounds the recovered fraction of the true gap from below. The timings in Table~\ref{tab:scale} sum the median search times over selected edges, with five runs per edge in alternating order on one Intel Xeon Platinum 8573C core. They include the Gram projection and positivity check. The common trial point, basis construction and subsequent certificate replay are outside the clocks.

\begin{table}[tb]
\centering
\caption{The percentages show how much of the measured gap the selected matching edges recover, expressed as \(100G/(U-L_2)\) for the \(k\) largest and \(k\) smallest mismatches. Both timings and the box count refer to the largest \(k\). The two search methods use the same decomposition.}\label{tab:scale}
\small
\begin{tabular*}{\linewidth}{@{\extracolsep{\fill}}rrrrrrrr@{}}
\toprule
& &\multicolumn{2}{c}{SOS (\%)}&\multicolumn{1}{c}{Boxes (\%)}&\multicolumn{2}{c}{Time (ms)}&\\
\cmidrule(lr){3-4}\cmidrule(lr){6-7}
\(m\)&\(k\)&Largest&Smallest&Largest&SDP&Boxes&Box count\\
\midrule
10&1&44.398&1.971&44.399&33.9&15.2&99\\
10&3&90.350&26.461&90.352&106.2&48.1&303\\
10&5&99.995&99.995&99.998&198.6&84.8&493\\
24&1&21.535&0.168&21.535&35.1&18.0&99\\
24&6&85.298&14.695&85.299&199.3&115.8&600\\
24&12&99.994&99.994&99.995&402.3&230.1&1220\\
50&1&10.975&0.020&10.975&32.7&17.7&99\\
50&13&87.620&15.529&87.621&441.9&242.5&1317\\
50&25&99.993&99.993&99.996&885.9&465.0&2519\\
\bottomrule
\end{tabular*}
\end{table}

At \(m=50\), the 13 largest mismatches gave a gain of \(0.02510\), compared with \(0.00445\) for the 13 smallest. Spatial subdivision took less time in every row. The recovered percentages for the same selected set differed by less than \(0.003\) percentage points. The timings describe independent edge solves. A joint network relaxation could redistribute the site and edge contributions across blocks.

\section{Asymmetric blocks and signed interactions}\label{sec:extensions}
\subsection{Unequal coefficients and blocks of arbitrary size}
Let vertex \(i\) have variables \(x_{i\ell}\) with weights \(\omega_{i\ell}>0\) summing to one. Define \(h_i=\sum_\ell\omega_{i\ell}x_{i\ell}\) and replace \(P_i\) by
\[
 P_i(x_i)=\sum_\ell\omega_{i\ell}
  (a_{i\ell}x_{i\ell}^4/2+d_{i\ell}x_{i\ell}^2-2b_{i\ell}x_{i\ell}).
\]
Here \(a_{i\ell},d_{i\ell}>0\) and fields are arbitrary. Equal weights, equal coefficients and opposite fields for two variables recover \eqref{eq:model}.

\begin{proposition}\label{prop:blocks}
For any positive prices with \(W=\diag(w)\succeq J\), the sum of the following scalar minima bounds the optimum from below:
\begin{align*}
 \min_{z\in\R}\left\{w_i z^2+\sum_\ell\omega_{i\ell}
      \psi_{i\ell}(b_{i\ell}+w_i z)\right\},\qquad
 \psi_{i\ell}(v)=\min_x\{a_{i\ell}x^4/2+d_{i\ell}x^2-2vx\}.
\end{align*}
For a positive candidate mean, \(w_i=(Jh)_i/h_i\) makes the quadratic replacement exact at that candidate when the edges are nonnegative.
\end{proposition}
\begin{proof}
Replace \(h^\top Jh\) by \(h^\top Wh\) and use
\(-w_i h_i^2=\min_z(w_i z^2-2w_i z h_i)\). Minimize jointly, performing the scalar \(x\) minimizations first. The last statement follows from \eqref{eq:laplace}.
\end{proof}

Each \(\psi\) is concave in its argument. Its minimizer solves \(ax^3+dx=v\), and \(\psi=-3ax^4/2-dx^2\) there. On a \(z\)-interval the chord joining rigorous lower endpoint values bounds the concave sum from below. Adding \(w_i z^2\) yields an explicitly minimized convex quadratic. With \(a_{\min}=\min_\ell a_{i\ell}\), \(b_{\max}=\max_\ell|b_{i\ell}|\), choose \(R>0\) with \(a_{\min}R^3>b_{\max}+w_i R\). At a joint optimum \(z=h_i\), so the largest absolute coordinate \(X\) satisfies \(a_{\min}X^3\le b_{\max}+w_i X\), proving \(|z|<R\). Subdivision thus provides a one-dimensional global check per site. The chord error decreases quadratically with interval length because \(|\psi''|\le2/d\).

The experiment used four configurations at \(m=8,12,16\), with blocks of two, three, four or alternating sizes, independent quadratic and quartic coefficients and unequal weights at half the vertices. Define \(F_i(h)\) as the weighted mean of the cubic responses to \(b_{i\ell}+(Jh)_i\). From \(h_i^0=2.25\) we compared Newton on \(h-F(h)=0\) and the simple update \(h^+=F(h)\). At a common residual threshold of \(10^{-13}\), Newton took four updates and the simple iteration took 33--35. Rational chord tests certified all twelve Newton candidates to absolute error below \(6.791\times10^{-7}\).

\subsection{When different blocks prefer different signs}

In three further mixed paths, changing the fields at one vertex reversed its preferred sign. The all-positive Newton runs converged to small residuals but at objective values exceeding those of a second feasible candidate by at least \(0.4267,\ 0.8455,\ 1.3897\), respectively. The second runs started at magnitude 2.25 with signs of the weighted mean fields. Even a single shifted price test at each improved point failed to certify the requested accuracy. The following construction separates sign choices without enumerating all sign vectors on a path.

\begin{proposition}\label{prop:signs}
Take any positive vector \(u\), put \(W=\diag((Ju)_i/u_i)\), \(w_i=W_{ii}>0\), and assume nonnegative edges. For signs \(\sigma_i\in\{-1,1\}\) let \(y_i=\sigma_i u_i\), \(\gamma=Jy-Wy\). Define the factors
\[
 F_i(\sigma)=\gamma_i y_i+\min_{\sigma_i z\ge0}
 \left[w_i z^2+\sum_\ell\omega_{i\ell}
  \psi_{i\ell}(b_{i\ell}+\gamma_i+w_i z)\right].
\]
Then \(\min_\sigma\sum_i F_i(\sigma)\) is a global lower bound. On a path with \(m\ge2\) it requires \(8m-8\) scalar factors and a linear number of comparisons and additions.
\end{proposition}
\begin{proof}
By \eqref{eq:laplace}, \((h-y)^\top(W-J)(h-y)\ge0\), giving
\[
 -h^\top Jh\ge-h^\top Wh-2\gamma^\top h+\gamma^\top y .
\]
On each closed orthant, \(z=h_i\) is admissible in the scalar representation of \(-w_i h_i^2\). Freeing the block coordinates after introducing \(z\) gives the claimed factor. The union of the orthants covers every mean, including zeros. Since
\(\gamma_i=\sum_{j\ne i}J_{ij}u_j(\sigma_j-\sigma_i)\),
only the two neighboring signs and the current sign enter an interior factor. There are four configurations at each endpoint and eight elsewhere. With dummy endpoint signs and initial cost \(D_0(0,\sigma)=0\), use
\[
 D_i(\sigma,r)=\min_l\{D_{i-1}(l,\sigma)+F_i(l,\sigma,r)\}
\]
and take \(\min_\sigma D_m(\sigma,0)\). Induction minimizes exactly over the discarded signs. The operation count excludes scalar factor computation.
\end{proof}

We used \(u_i=|h_i|\) from the second candidate and outward-rounded rational chords on each half-line. The compact interval argument applies with \(b_{\max}\) replaced by \(\max_\ell |b_{i\ell}+\gamma_i|\) for each sign configuration, since the optimizing \(z\) is the projection of the mean onto the half-line. With \(56,88,120\) factors the three certified gaps were below \(1.886,2.211,2.143\) times \(10^{-7}\), respectively. All three second candidates took four Newton updates versus 35--37 fixed-point updates at the stated residual tolerance. At a high-degree vertex the number of neighboring sign configurations can grow exponentially.

\subsection{Using the price bound in spatial branch and bound}\label{sec:spatial}
On a mean box \(\mathcal B=\prod_i[l_i,u_i]\) the following localized bound remains valid for signed graphs, even when no switch makes every edge nonnegative. Let \(D=\diag(w)-J\succeq0\). Then
\[
 \min_{h\in\mathcal B,t}E(h,t)\ \ge\
 \sum_i\min_{p\in\{s^2:l_i\le s\le u_i\}}\big(g_i(p)-w_i p\big)
       +\min_{h\in\mathcal B}h^\top D h .
\]
This follows by taking separate minima in the price identity. Each one-dimensional minimum occurs at an endpoint or at the high stationary root. When \(D=\alpha vv^\top\), the final minimum is \(\alpha\) times the squared distance of the interval \(v^\top\mathcal B\) from zero. The bound becomes exact on singleton boxes.

We used longest-side bisection and took the maximum of this bound and a second-order lower estimate at the box center. For the examples below \(a=d=1\). With \(p_0=\min_{s\in[l_i,u_i]}s^2\), the reduced on-site second derivative divided by two is at least \(k_i=g_i'(p_0)+2p_0g_i''(p_0)\) if \(g_i''(p_0)\ge0\), and at least \(k_i=1\) otherwise. This follows from \eqref{eq:curv} and the partial convexity argument in Proposition~\ref{prop:curvature}. The Taylor quadratic with diagonal coefficients \(k_i-w_i\) is therefore a lower model and separates on a box. An incumbent proposed by local iterations was evaluated exactly and held fixed during the certification run.

We tested the two-site example and a triangle with \(a=d=1,b=2\), diagonal 4 and edge weights \(J_{12}=J_{23}=1/10,\ J_{13}=-1/10\). The triangle's sign product is negative. The price \(w_i=4.1\) gives \(D=vv^\top/10\), \(v=(1,-1,1)^\top\). In the two-site case use \(w=(1/2+\lambda/10,4+1/(10\lambda))\) with \(\lambda=24.356874596805\). In both cases each absolute mean is at most 2 at a stationary point. Indeed at the largest magnitude \(M>0\), \(1+M^2\le\max_i\sum_j|J_{ij}|\le5\). Global sign symmetry allows \(h_1\ge0\).

\begin{table}[tb]
\centering
\caption{We used exact arithmetic for both instances, counted the root and all evaluated children, and rounded the gap bounds upward.}\label{tab:bb}
\small
\begin{tabular*}{\linewidth}{@{\extracolsep{\fill}}lrrr@{}}
\toprule
Instance & Taylor boxes & Combined boxes & Final combined gap\\
\midrule
Two sites&147&115&\(9.55\times10^{-7}\)\\
Triangle with a negative cycle&623&521&\(8.38\times10^{-7}\)\\
\bottomrule
\end{tabular*}
\end{table}
Adding the price test reduced box counts by \(21.8\%\) and \(16.4\%\), respectively (Table~\ref{tab:bb}). When we used the localized price bound alone, the pair required 19,031 boxes and the triangle reached the 200,000-box limit without a certificate.

\subsection{Low-rank interactions without prescribed pairs}
A separate pilot used 40 objectives of the form
\[
 \sum_i (a_i x_i^4/4+d_i x_i^2/2-b_i x_i)-\tfrac12\|U^\top x\|^2
\]
with two or three columns of \(U\) and no assumed pairing. A Python search subdividing directions in the reduced space \(U^\top x\) took a median \(1.46\) ms, versus \(0.0575\) ms for eight starts of a native reduced Newton method. The eight-start method matched the reference objective on all 40 instances. The angular search also returned independently verified lower bounds. The times include different outputs and implementation languages.

\section{Discussion and perspectives}

A triple of physical variables omits one coordinate at one endpoint of an edge. This leaves the cross moment of the two means undetermined. Two complementary triples can enforce that moment. If we first change coordinates to means and contrasts, a single block can enforce it. Proposition~\ref{prop:physical} shows why it pays to choose the coordinates before selecting the cliques of a sparse relaxation.

On the 50-vertex network, selecting the 13 edges with the largest mismatches recovered more than five times as much of the measured gap as selecting the 13 with the smallest. Ranking edges this way makes sense when local coefficients and edge weights are comparable. On a heterogeneous graph, the cost of transmitting a discrepancy to an anchor also matters. Given a fixed memory budget, one could use the gains in Corollary~\ref{cor:packing} to select paths and compare that choice with exhaustive search on small graphs. Can one strengthen the bound by splitting the transfer in \eqref{eq:transfer} over parallel routes according to their effective resistance?

The test for directed blocks relies on a distribution supported on at most two squared means in \eqref{eq:sos-law}. Unequal local fields can change that support. To extend the test to asymmetric pairs and triples, one could classify their contact sets and check whether the moments agree on overlapping blocks. When the signs around a cycle have negative product, Proposition~\ref{prop:signs} suggests minimizing over signs after computing the local bounds. The cost would depend on the treewidth of the graph that joins signs occurring in a common factor.

In Table~\ref{tab:sweep} we varied the coupling strength while keeping the elimination width fixed. Varying both would help distinguish the cost of fill from the effect of strong interactions on the number of Newton steps. On a grid, one could also measure how many nodes a spatial branch-and-bound algorithm prunes per extra second spent computing bounds. At each node the algorithm would first evaluate the restricted price bound. It would then add a directed block if the estimated gain could close the remaining gap to the incumbent. Estimating that gain requires tracking which contacts the node bounds exclude.

The experiments of Wang, Ge and Fancey \cite{Wang} suggest a way to test \eqref{eq:model}. One could fit the site energies to load--displacement curves from individual pairs, estimate the interaction matrix from coupled specimens and predict equilibrium curvatures on specimens held out of the fit. The prediction errors would help assess the symmetry assumption and the fitted interactions. The certificate bounds the optimization error for the fitted energy. Friction, loading history and snap-through dynamics require separate measurements.

Paired Newton Control (PNC) could allocate commands to paired actuators. Suppose the stage objective at state \(y\) has the form \eqref{eq:model} and satisfies the nonzero contact condition in Theorem~\ref{thm:contact}(2). Write \(u_\sigma(y)\) for the commands obtained from the two optimal sign choices. For dynamics \(y^+=f(y,u,\eta)\), a disturbance set \(\mathcal D\), admissible inputs \(\mathcal U(y)\), a candidate Lyapunov function \(V\) and a positive definite function \(\alpha\), consider the set
\[
 \mathcal S(y)=\left\{\sigma\in\{-1,1\}\ \middle|\
 \begin{aligned}
 &u_\sigma(y)\in\mathcal U(y),\\[-2pt]
 &\sup_{\eta\in\mathcal D} V(f(y,u_\sigma(y),\eta))\le V(y)-\alpha(y)
 \end{aligned}\right\}.
\]
Each surviving command minimizes the stage cost subject to these restrictions. If both signs fail, the price certificate still gives a lower bound. Which sign policies keep \(\mathcal S(y)\) nonempty throughout an invariant region? For persistent disturbances one could seek decrease outside a target set and invariance inside it. In an adaptive version, Human-Centered Learning Mechanics (HCLM, \href{https://arxiv.org/abs/2605.22940}{arXiv:2605.22940}) could restrict coefficient updates through externally specified risk limits. One would then need to determine which parameter updates preserve recursive feasibility and a common Lyapunov inequality under model error.

\section*{Statements and Declarations}
\subsection*{Funding}
This work received no specific grant from any funding agency in the public, commercial or non-profit sectors.

\subsection*{Competing interests}
The author declares no financial or non-financial interests relevant to this work.

\subsection*{Data and code availability}
Online Resource 1 contains the source code, instance generators, synthetic inputs, timing records and rational certificates. The script \texttt{verify\_all.py} checks the certificates, recomputes the summary statistics and regenerates the figures. The same files are available on GitHub at \href{https://github.com/kimphuctran/paired-quartic-networks/tree/fe49b50b17c8b031da2fd6a6ad7d9a8b9de91b93}{\texttt{kimphuctran/paired-quartic-networks}} (commit \texttt{fe49b50b17c8}).

\appendix
\fontsize{10.5pt}{12.8pt}\selectfont
\section{Rational coefficient check for the matching bound}\label{app:uniform}

This appendix verifies \eqref{eq:localtest} on the entire parameter interval. The test involves polynomials in two variables and rational arithmetic. The script \texttt{gain/uniform.py} in Online Resource 1 implements the coefficient operations below.

Use \(X=x\in[0,1/4]\), \(\rho=1+X\), \(\lambda=X/32\) and \(\delta=\lambda X/4\). For the anchor take \(p=3,\ y=h_i^2/3,\ c=-39299/8192\). For its partner take \(p=q,\ y=h_j^2/q,\ c=-193/98\), so that \(s_j=\rho y\). In each row use the corresponding \(w,d,b\) of Theorem~\ref{thm:sharp}. The unmodified residual is \(A_0 y^2+B_0 y+C_0\) with
\[
 A_0=p^2/2,\qquad B_0=p(d-w+3t^2),\qquad C_0=t^4/2+dt^2-2bt-c.
\]
Let \(l=7(1-t)/5\) and \(H=2l-1\). With the modification in \eqref{eq:localtest}, the new coefficients \(A,B,C\) are
\[
\begin{array}{c|ccc}
 & A-A_0 & B-B_0 & C-C_0 \\ \hline
 i &-\lambda-\lambda^2\rho&\lambda\rho &\delta-\lambda X\\
 j &-\lambda^2\rho^3&\lambda\rho^2 H&
       \delta-\lambda\rho^2 l^2-2\lambda^2\rho^3 H^4 .
\end{array}
\]
Put \(D=4AC-B^2\). It suffices to check \(A,C\ge0\), \(B\ge0\) on the two exterior rays \(|t|\ge T\), and \(D\ge0\) on the interior \(|t|\le T\). Indeed \(A>0\) follows directly from the formulas. Use \((T,t_0)=(5/4,1/8)\) at \(i\) and \((4/5,2/7)\) at \(j\).

For each of \(A,B,C,D\) set \(X=u/[4(1+u)]\) and multiply by \((1+u)^n\), with \(n=(3,2,2,5)\) for \(i\) and \(n=(5,3,5,10)\) for \(j\), respectively. For a finite oriented interval \(a\to b\) substitute \(t=(a+bv)/(1+v)\) and multiply by \((1+v)^4\). For a ray starting at \(a\) substitute \(t=a+\operatorname{sign}(a)v\). Here \(u,v\ge0\), and endpoints follow by continuity. The tests for each site are
\begin{center}
\begin{tabular}{@{}cl@{}}
\toprule
Polynomial & Intervals or rays in \(t\)\\
\midrule
\(A\) & constant in \(t\)\\
\(B\) & outward rays from \(-T,T\)\\
\(C\) & outward rays from \(-1,2\), and \(1\to-1,\ 1\to2\)\\
\(D\) & \(t_0\to T,\ t_0\to-T\)\\
\bottomrule
\end{tabular}
\end{center}
A term \(c_{ab}X^a t^b\) on a finite interval \(r\to s\) contributes
\(c_{ab}4^{-a}u^a(1+u)^{n-a}(r+sv)^b(1+v)^{4-b}\).
Expansion gives nonnegative coefficients in 15 of the 18 tests. In the other three write the result as \(\sum_{k=0}^4 P_k(u)v^k\). Only \(P_1\) has negative coefficients. The following entries bound the strictly positive coefficients of \(4P_0P_2-P_1^2\) from below. In each row the coefficients in degrees zero and one vanish and every degree from two through \(2n\) occurs.
\begin{center}
\begin{tabular}{@{}lcr@{}}
\toprule
Test & Interval & Lower bound\\
\midrule
\(D\) at \(i\) & \(1/8\to-5/4\)& \(9\)\\
\(C\) at \(j\) & \(1\to2\)& \(3/1000\)\\
\(D\) at \(j\) & \(2/7\to4/5\)& \(8/1000\)\\
\bottomrule
\end{tabular}
\end{center}
Thus the first three terms form a nonnegative quadratic in \(v\). The other two terms are nonnegative on the quadrant. This proves \eqref{eq:localtest} without sampling \(X\).

\section{What changes under Gaussian initialization?}\label{app:gauss}

For independently drawn initial means, consider a path with \(1/128\le J_{i,i+1}\le1/16\), with \eqref{eq:window} and the scale bounds of Theorem~\ref{thm:fourrates}.

\begin{proposition}
For \(K\) starts of ordinary DCA, each with independent \(x_i^\pm\sim N(0,1)\), the probability that any iterate reaches absolute error at most \(10^{-6}\) is at most
\(\min\{1,2K(0.958)^m\}\).
\end{proposition}
\begin{proof}
A vector with both a positive and a negative normalized mean of magnitude at least one cannot meet the tolerance. First take absolute means. If some \(|H_i|\le0.1\), its original on-site cost, including the diagonal coupling, is at least the optimized zero value minus \(3.344(0.1)^2\) in normalized units because \(g_i\) is increasing. Replacing it by \(H_i=1,T_i=1/2\) improves that cost by at least \(3/32-0.03344\), with no edge loss. Otherwise the original path has a sign-changing edge and absolute values alone improve the objective by at least \(4(1/128)(0.1\cdot15/16)^2>0.00027\).

Set \(r=1.1,\ \gamma=0.162\). Call \(i\) protected if \(|H_i^0|\ge1.1\) and \(|H_j^0|\le4.2r^{|i-j|}\) for all \(j\). The DCA equation is \(f(H^+)=CH\). Each \(f_i\) is odd and strictly increasing because partial minimization of \(P_i\) preserves strong convexity in the mean. The envelope \(|H_j^1|\le2.4r^{|i-j|}\) follows from \(4.2(3.344+\gamma r)<2.4(1+2.4^2)\), and persists thereafter. At the protected site the input with the initial sign is at least \(3.125(1.1)-4.2\gamma r>2.68\) initially and at least \(3.125-2.4\gamma r>2.68\) later if the signed amplitude stays at least one. Both exceed \(f_i(1)\le2+3(0.475)^2\). Induction proves persistence.

Let \(I_i=\mathbf1_{\{H_i^0\ge1.1\}}\) and \(V_i=(H_i^0)^2\mathbf1_{\{|H_i^0|>4.2\}}/4\).
An outlier of magnitude \(x>4.2\) can violate the envelope for at most
\(1+2\log(x/4.2)/\log r\le x^2/4\) sites, as follows by maximizing the ratio to \(x^2\).
Thus absence of a protected positive site implies \(\sum I_i\le\sum V_i\).
The \(H_i^0\) are independent centered normal variables with variance \(1/(2A_i^2)\). With \(\alpha=(15/16)^2\), exponential Markov's inequality gives
\[
 \Pr(\text{no protected positive site})
 \le\prod_i\mathbb E e^{2(V_i-I_i)}
 \le [1-(1-e^{-2})p+\delta]^m,
\]
where \(p=\frac12\operatorname{erfc}(1.1\cdot17/16)>0.04915\) and
\(\delta=\sqrt{\alpha/(\alpha-1/2)}\operatorname{erfc}(4.2\sqrt{\alpha-1/2})<0.00042\).
The first bounds the positive tail from below. The second integrates \(e^{H^2/2}\) on the outlier tail at the largest variance. The bracket is below \(0.958\). Sign symmetry and a union bound over starts finish the proof.
\end{proof}

At \(m=256,\ K=8\) the bound is below \(2.72\times10^{-4}\). This upper bound applies to ordinary DCA with the stated Gaussian law.
\section{Comparison with singleton certificates}
For \eqref{eq:model} with arbitrary \(J\succeq0\), define \(L_1\) as the largest lower bound obtainable by decomposing \(E-L_1\) in the \(x_i^\pm\) variables into nonnegative univariate polynomials plus a nonnegative quadratic. Let \(L_2=\sup_{\diag(w)\succeq J} L(w)\) be the pair bound in Section~\ref{sec:price}.

\begin{proposition} For \(a_i,d_i,b_i>0\), \(L_1\le L_2\le E_*\). If \(L_1<E_*\), then \(L_1<L_2\).

\end{proposition}\begin{proof} Given \(D_w=\diag(w)-J\succeq0\), \(w_i>0\), put \(\kappa_i=(w_i-d_i)/a_i\), \(\delta_i=b_i/w_i\). Direct expansion gives
\[
 E-\ell(w)=h\tr D_w h+\sum_i\left[
 \frac{a_i}4\sum_{\pm}((x_i^\pm)^2-\kappa_i)^2+w_i(t_i-\delta_i)^2\right],
\]
\[
 \ell(w)=-\sum_i\left(\frac{(w_i-d_i)^2}{2a_i}+\frac{b_i^2}{w_i}\right).
\]
The maximum is attained since \(\ell\) tends to minus infinity at infinity and as any positive price approaches zero. Strict feasibility and the semidefinite optimality conditions give \(X\succeq0\) with \(D_w X=0\) and \(X_{ii}=\kappa_i-\delta_i^2\). Thus \(\kappa_i\ge\delta_i^2>0\).

To show no singleton decomposition gives more, define a linear functional. Evaluate univariate terms by averaging over \(\pm\sqrt{\kappa_i}\) with probabilities chosen for mean \(+\delta_i\) or \(-\delta_i\) as appropriate. Evaluate quadratics with \(x_i^\pm=\xi_i\pm\delta_i\), where \(\xi\) is centered with covariance \(X\). These prescriptions agree on constants, linear terms and individual second moments, so the functional is well-defined and nonnegative on the proposed decompositions. Applied to the right side above it gives zero by \(\operatorname{tr}(D_w X)=0\). Hence \(L_1=\max\ell\).

If \(X=0\), \(h=0,t=\delta\) is exact. Otherwise some \(\kappa_i>\delta_i^2\). For that pair the bracket is coercive and cannot vanish. Indeed equality requires \(t_i=\delta_i>0\) and \((h_i+t_i)^2=(h_i-t_i)^2=\kappa_i\), which force \(h_i=0\) and \(\kappa_i=\delta_i^2\). Minimizing each bracket separately at the maximizing prices therefore raises the bound strictly, as claimed.\end{proof}

\end{document}